\documentclass[11pt]{article}
\usepackage[letterpaper,margin=1.08in,top=1in,bottom=1in]{geometry}
\usepackage{amsmath,amssymb,amsthm,mathtools}
\ifdefined\XeTeXversion
  \usepackage[no-math]{fontspec}
\else
  \usepackage[T1]{fontenc}
  \usepackage{lmodern}
\fi
\usepackage{microtype}
\usepackage{graphicx,booktabs,algorithm,algorithmic,needspace}
\usepackage{caption}
\usepackage{aliascnt}
\numberwithin{equation}{section}

\newcommand{\newaliasedtheorem}[2]{%
  \newaliascnt{#1}{theorem}%
  \newtheorem{#1}[#1]{#2}%
  \aliascntresetthe{#1}%
}

\theoremstyle{plain}
\newtheorem{theorem}{Theorem}[section]
\newaliasedtheorem{lemma}{Lemma}
\newaliasedtheorem{proposition}{Proposition}
\newaliasedtheorem{corollary}{Corollary}

\theoremstyle{definition}
\newaliasedtheorem{definition}{Definition}

\theoremstyle{remark}
\newaliasedtheorem{remark}{Remark}

\usepackage[hidelinks,bookmarksnumbered,pdfversion=1.5]{hyperref}
\hypersetup{
  pdftitle={Kernel Interpolation with Continuous Randomly Pivoted Cholesky},
  pdfauthor={Qin Fang, Jianyu Mou, Lei Shi, Min Xu, and Ran Zhang}
}
\usepackage[capitalize,nameinlink,noabbrev]{cleveref}
\crefname{subsection}{Section}{Sections}
\Crefname{subsection}{Section}{Sections}

\newcommand{\citeloc}[2]{\cite[\hyperlink{cite.#2}{#1}]{#2}}

\DeclareMathOperator{\tr}{tr}

\newcommand{\R}{\mathbb{R}}
\newcommand{\E}{\mathbb{E}}
\renewcommand{\P}{\mathbb{P}}
\newcommand{\Hk}{\mathcal{H}_k}

\newcommand{\NeumannRPCFinal}{3.93}
\newcommand{\NeumannIIDFinal}{7.98}
\newcommand{\NeumannRPCInitial}{2.21}
\newcommand{\NeumannIIDInitial}{2.98}

\allowdisplaybreaks[2]
\title{Kernel Interpolation with\\Continuous Randomly Pivoted Cholesky\footnote{%
  All authors contributed equally to this work.
  The work of Lei Shi is supported by National Natural Science Foundation of China [project 12571099].
  The work of Min Xu is supported by National Natural Science Foundation of China [project 62273070].}}
\author{%
  Qin Fang\textsuperscript{1}, Jianyu Mou\textsuperscript{2},
  Lei Shi\textsuperscript{3,4}, Min Xu\textsuperscript{2}, and Ran Zhang\textsuperscript{5}\\[1em]
  \textsuperscript{1}Information and Engineering College,\\
  Dalian University, Dalian 116622, China\\
  \textsuperscript{2}School of Mathematical Sciences,\\
  Dalian University of Technology, Dalian 116024, China\\
  \textsuperscript{3}School of Mathematical Sciences,\\
  Fudan University, Shanghai 200433, China\\
  \textsuperscript{4}Shanghai Key Laboratory for Contemporary Applied Mathematics,\\
  Fudan University, Shanghai 200433, China\\
  \textsuperscript{5}School of Mathematics,\\
  Shanghai University of Finance and Economics, Shanghai 200433, China\\
  Email: \href{mailto:fangqin@dlu.edu.cn}{fangqin@dlu.edu.cn},
  \href{mailto:jianyumou@163.com}{jianyumou@163.com},
  \href{mailto:leishi@fudan.edu.cn}{leishi@fudan.edu.cn},\\
  \href{mailto:wolf_hsu@dlut.edu.cn}{wolf\_hsu@dlut.edu.cn},
  \href{mailto:zhang.ran@mail.sufe.edu.cn}{zhang.ran@mail.sufe.edu.cn}%
}
\date{}
\makeatletter
\renewcommand{\maketitle}{%
  \begin{center}
    {\LARGE\mdseries \renewcommand{\thefootnote}{\textdagger}\@title\par}
    \setcounter{footnote}{0}%
    \ifx\@author\@empty\else\medskip{\large\begin{tabular}[t]{c}\@author\end{tabular}\par}\fi
  \end{center}\smallskip}
\makeatother
\begin{document}
\maketitle
\begin{abstract}
In this paper, we derive error bounds for kernel
interpolation at nodes selected by continuous randomly pivoted Cholesky
(RPCholesky) in terms of the spectrum of the kernel integral
operator. With high probability, the squared worst-case $L^2$ error
over the native-space unit ball is at most twice any
prescribed eigenvalue of this operator, uniformly beyond an explicit
spectrum-dependent node threshold, and a corresponding bound
holds in expectation. When the eigenvalues of this operator satisfy a two-sided
polynomial decay law, we obtain high-probability $L^2$
interpolation rates that hold simultaneously for all node counts,
attaining the optimal algebraic exponent with a logarithmic loss.
The proof combines residual trace bounds with a spectral cutoff and
trace-moment estimates to bound the operator norm of the residual
integral operator. Numerical experiments on a Green kernel confirm convergence
consistent with the theoretical bounds. In tests with Mat\'ern
and Gaussian kernels, continuous RPCholesky achieves higher accuracy
than uniform iid sampling and faster construction than the tested
$P$-greedy methods, while matching the accuracy of continuous volume
sampling on the Gaussian kernel at much lower cost.
\end{abstract}

{\small\noindent\textbf{Keywords.} kernel interpolation, continuous randomly pivoted Cholesky, spectral error bounds\par}
{\small\noindent\textbf{MSC 2020.} 65D05, 41A25\par}

\section{Introduction}\label{sec:introduction}
Kernel methods are widely used in machine learning, approximation theory,
and scientific computing, with applications ranging from support vector
regression~\cite{steinwart2008support} and scattered data
interpolation~\cite{wendland2005scattered} to numerical
quadrature~\cite{belhadji2020volume} and meshfree methods for partial
differential equations~\cite{schaback2006kernel}. The influence of center
placement on approximation accuracy and numerical stability has motivated
the development of several node selection strategies. These include continuous
volume sampling (CVS)~\cite{belhadji2020volume}, the $P$-greedy algorithm~\cite{demarchi2005near},
and continuous randomly pivoted Cholesky (RPCholesky)~\cite{epperly2023kernel},
among others. In kernel interpolation, the chosen nodes determine both the trial space and
the entries of the coefficient matrix in the interpolation system, and
hence its condition number~\cite{schaback1995error}. Thus, the
challenge is to construct node sets with favorable approximation
properties while keeping the computational cost of node selection
manageable.

Let $\Omega\subset\R^d$ be the closure of a bounded, nonempty open set, and let $k:\Omega\times\Omega\to\R$ be a continuous, symmetric, strictly positive
definite kernel. Its native space $\Hk$ is a separable Hilbert space.
For any target function $f\in\Hk$ and any $x\in\Omega$, $k(\cdot,x)$ belongs to $\Hk$ and satisfies
the reproducing property $\langle f,k(\cdot,x)\rangle_{\Hk}=f(x)$.
A finite set of distinct interpolation nodes $X_n=\{x_1,\ldots,x_n\}\subset\Omega$ defines the
trial space $V_{X_n}:=\operatorname{span}\{k(\cdot,x_j):1\leq j\leq n\}$.
The interpolant $I_{X_n}f\in V_{X_n}$ is uniquely determined by
$I_{X_n}f(x_j)=f(x_j)$ for $1\leq j\leq n$.
Since $k$ is strictly positive definite and the nodes are distinct, the kernel matrix
$k(X_n,X_n):=\bigl[k(x_i,x_j)\bigr]_{i,j=1}^n$
is positive definite. The interpolation conditions and the reproducing property give $f-I_{X_n}f\perp V_{X_n}$ in $\Hk$, and hence $I_{X_n}=\Pi_{V_{X_n}}$, where $\Pi_{V_{X_n}}$ (abbreviated $\Pi_{X_n}$) is the orthogonal projection from $\Hk$ onto $V_{X_n}$.

As noted above, the challenge is to choose a set of interpolation
nodes so that assembling the kernel matrix and solving the resulting linear system remain
computationally feasible. The simplest baseline is uniform iid sampling, which incurs negligible selection cost but ignores the kernel and can produce clustered nodes and uneven coverage of $\Omega$, leading to poorly conditioned kernel matrices and slower error decay. By contrast, CVS draws $n$
nodes from a joint density proportional to the determinant of the corresponding kernel
matrix~\cite{belhadji2020volume}. For a fixed target $f$ given by a kernel integral,
\citeloc{Theorem~4}{belhadji2020volume} gives a spectral bound on
$\E[\|f-I_{X_n}f\|_{\Hk}^{2}]$. A Gibbs sampler with conditional rejection sampling can generate an approximate CVS draw within a fixed total-variation tolerance using
$O(n^7\log n/\tau_{n-1})$ arithmetic operations in expectation
(see~\citeloc{Theorem~1.3 and Lemma~5.1}{rezaei2019polynomial}
and~\citeloc{Section~4}{epperly2023kernel}).\footnote{The spectral tails
$\tau_r$ are defined in \cref{sec:results}.}

For sequential node selection, greedy kernel methods provide an established
way to choose an informative subset from a training set of $M$ candidate
points~\cite{wenzel2024datadriven}. One such method is the
$P$-greedy algorithm~\cite{demarchi2005near}, whose continuous form
starts from $X_0=\varnothing$ and selects each new node
by maximizing the current power function over $\Omega$, i.e.,
\[
  x_{i+1}\in\operatorname*{arg\,max}_{x\in\Omega\setminus X_i} P_{X_i}(x),
  \qquad X_{i+1}=X_i\cup\{x_{i+1}\},\qquad i\geq 0.
\]
At each $x\in\Omega$, the power function $P_{X_i}(x)$ is the norm of the
error functional $f\mapsto f(x)-(I_{X_i}f)(x)$ on $\Hk$~\cite{light1998power,schaback1995error}.
Taking the supremum over the native-space unit ball $\{f\in\Hk:\|f\|_{\Hk}\leq1\}$ gives
\[
 P_{X_i}(x):=\sup_{\|f\|_{\Hk}\leq1}|f(x)-(I_{X_i}f)(x)|,
 \qquad x\in\Omega.
\]
It therefore provides a node selection criterion that does not depend on the target function.

For Sobolev native spaces, this algorithm achieves optimal
algebraic rates for the worst-case $L^\infty$ interpolation error over the
native-space unit ball~\cite{santin2017pgreedy,wenzel2021stabilized}.
However, selecting each new node requires a global maximization, which in
practice is often approximated by searching over $M$ candidate points.
In the implementation of the $P$-greedy algorithm, partial Cholesky factorization of the kernel matrix selects the next pivot by maximizing the residual diagonal entry, which equals $P_{X_i}(x)^2$, over the remaining candidates~\citeloc{Section~2.1}{santin2017pgreedy}. With kernel columns computed as needed, selecting $n$ nodes requires $O(Mn^2)$ arithmetic operations beyond kernel evaluations and $O(Mn)$ storage~\cite{chen2025rpcholesky}. Large candidate sets can therefore impose substantial computational and storage demands.

Retaining the power function as a guide for node selection, continuous
randomly pivoted Cholesky (RPCholesky) avoids a fixed candidate set~\cite{epperly2023kernel}. Given the current node set $X_i$, it samples the next node $x_{i+1}$
from $\Omega$ with conditional density $\rho_i(x)\propto P_{X_i}(x)^2$. A rejection-sampling implementation maintains a Cholesky factor for the
$n$ selected nodes and tests proposals sequentially until one is accepted
as the next node. This requires $O(n^2)$ storage for the factor and avoids
updating all $M$ candidates at every stage. Excluding kernel evaluations
and proposal generation, testing one proposal for the $i$th node costs
$O(i^2)$ arithmetic operations~\cite{epperly2023kernel}. Its expected number of arithmetic operations
can be smaller than that of candidate-based $P$-greedy when the expected
number of proposals at each of the first $n$ stages is small relative
to $M/n$. Moreover, for the same node count, \citeloc{Theorem~4}{epperly2023kernel}
gives a total expected arithmetic cost bound of $O(n^3/\tau_{n-1})$ for exact RPCholesky
rejection sampling. Consequently, the corresponding cost bound for CVS is $O(n^4\log n)$
times that for continuous RPCholesky. In this work, we therefore use continuous RPCholesky
to sample the nodes.

To quantify interpolation accuracy, we follow~\cite{santin2016approximation} in defining the associated
worst-case $L^2$ error for a finite-dimensional subspace $V\subset\Hk$ by
\begin{equation}\label{eq:intro-error}
 e_2(V):=\sup_{\|f\|_{\Hk}\leq1}\|f-\Pi_V f\|_{L^2(\Omega)}.
\end{equation}
Here $\Pi_V$ denotes the orthogonal projection onto $V$ in $\Hk$.
For a fixed node set $X_n$, we write $e_2(X_n):=e_2(V_{X_n})$ for the worst-case
$L^2$ error of kernel interpolation, since $I_{X_n}=\Pi_{X_n}$.
The squared worst-case $L^2$ error satisfies the exact identity
$e_2(X_n)^2=\|\widetilde T_{X_n}\|$,
where $\widetilde T_{X_n}$ is the residual integral operator on
$L^2(\Omega)$, defined in \cref{def:residual-operator}. The problem therefore
reduces to controlling this operator norm for the node sets generated.
For each fixed $g\in L^2(\Omega)$
with $\|g\|_{L^2(\Omega)}\leq 1$,
\citeloc{Theorem~1}{epperly2023kernel} gives an upper bound on
$\E[\langle g,\widetilde T_{X_n}g\rangle_{L^2(\Omega)}]$ under an explicit condition
on the number of continuous RPCholesky nodes.

However, a maximizer of
$\langle g,\widetilde T_{X_n}g\rangle_{L^2(\Omega)}$ in this unit ball
may depend on the sampled node set, so the expected quadratic form for each fixed $g$
can be small even when the residual operator norm is large on individual
draws. We thus seek a sufficient node count to ensure that, with high probability,
$e_2(X_n)$ is at most a prescribed tolerance when $X_n$ is sampled by continuous RPCholesky.
This amounts to controlling the upper tail of the residual operator norm. In this paper,
we extend the matrix RPCholesky analysis in~\citeloc{Theorem~1.4}{epperly2026analysis}
to the trace-class residual operators arising in continuous RPCholesky.
For every integer $r\geq1$, we prove that, with probability at least $1-\delta$, the worst-case
$L^2$ interpolation error satisfies
\[
 e_2(X_n)\leq\sqrt{2\lambda_{r+1}},
 \qquad\text{for all }n\geq N_r(\delta).
\]
The sufficient node count is bounded in terms of the eigenvalues $\lambda_1\geq\lambda_2\geq\cdots>0$ of the kernel integral operator by
\[
 N_r(\delta)\lesssim
 \left(r+\frac{\tau_r}{\lambda_{r+1}}\right)
 \log\frac{2r}{\delta}.
\]
The notation and precise statements are given in \cref{sec:results}.

As shown in~\citeloc{Theorem~2}{santin2016approximation},
among all $r$-dimensional subspaces of $\Hk$, the smallest worst-case
$L^2$ error \eqref{eq:intro-error} is $\sqrt{\lambda_{r+1}}$. Thus, with
probability at least $1-\delta$, interpolation at the first
$N_r(\delta)$ nodes selected by continuous RPCholesky has worst-case $L^2$ error at most $\sqrt2$ times this optimum. We also prove that, with high probability, an upper bound on $e_2(X_n)$
holds simultaneously for all node counts of at least two when
the eigenvalues satisfy a polynomial upper bound with decay
exponent greater than one. Up to a logarithmic factor, the error bound decays algebraically with half
the exponent in the eigenvalue upper bound. If the eigenvalues also satisfy
a matching lower bound, this algebraic exponent is optimal.

Our numerical experiments verify the proved error bounds and assess interpolation accuracy and total construction time across different methods.
For a Green kernel, exact worst-case $L^2$ errors decay at a rate
consistent with the bound over the tested range.
In tests with Mat\'ern and Gaussian kernels, continuous
RPCholesky yields lower median estimated relative
$L^2(\Omega)$ errors than uniform iid sampling and shorter median total
construction times than the tested finite-candidate $P$-greedy methods.
In the Gaussian-kernel experiment, continuous RPCholesky also has
shorter median total construction times than both Gibbs-sampling
configurations for CVS at every tested node count.

The remainder of this paper is structured as follows.
In \cref{sec:results}, we introduce the mathematical setting and state
the main high-probability error bounds and resulting convergence rates. \Cref{sec:proof} proves \cref{thm:main} using residual trace
estimates and a spectral cutoff argument.
\Cref{sec:experiments} describes the rejection-sampling implementation of continuous
RPCholesky and presents numerical experiments. \Cref{sec:discussion} summarizes the
findings and discusses future work.

\section{Setting and main results}\label{sec:results}
In this section, we formulate the problem setting and present our main results.
Let $J:\mathcal H_k\to L^2(\Omega),\,f\mapsto f$
denote the canonical embedding.
Here $L^2(\Omega)=L^2(\Omega,\mathrm{d}x)$, where $\mathrm{d}x$ denotes Lebesgue measure on $\Omega$.
Since functions in $\mathcal H_k$ are continuous and
$\Omega$ is the closure of an open set, $J$ is injective.
The continuity of $k$ and compactness of $\Omega$ also imply that
$J$ is Hilbert--Schmidt.

\begin{definition}\label[definition]{def:kernel-operator}
The kernel integral operator $T:L^2(\Omega)\to L^2(\Omega)$ associated
with $k$ is defined by
\begin{equation}\label{eq:operator-setting}
 (Tg)(x):=\int_\Omega k(x,y)g(y)\,\mathrm{d}y,
 \qquad g\in L^2(\Omega),\quad x\in\Omega.
\end{equation}
\end{definition}

For $g\in L^2(\Omega)$ and $f\in\mathcal H_k$, the definition of the
adjoint of $J$ and the reproducing property give
{\small\thickmuskip=2mu\relax
\[
 \langle J^*g,f\rangle_{\mathcal H_k}
 =\langle g,Jf\rangle_{L^2(\Omega)}
 =\int_\Omega g(t)f(t)\,\mathrm dt
 =\left\langle\int_\Omega g(t)k(\cdot,t)\,\mathrm dt,\,f\right\rangle_{\mathcal H_k}.
\]
}
Since this holds for every $f\in\mathcal H_k$, the adjoint satisfies
\begin{equation}\label{eq:embedding-adjoint}
 J^*g=\int_\Omega g(t)k(\cdot,t)\,\mathrm dt,\qquad g\in L^2(\Omega).
\end{equation}
Equations \eqref{eq:operator-setting} and \eqref{eq:embedding-adjoint} give $T=JJ^*$. Since $J$ is Hilbert--Schmidt, $T$ is a positive
trace-class operator~\citeloc{Section~4.3}{steinwart2008support} with
\[
 \operatorname{tr}T
 =\int_\Omega k(x,x)\,\mathrm{d}x<\infty.
\]
Strict positive definiteness of $k$, together with the injectivity
of $J$, implies that $T$ has infinite rank.
Let $\lambda_1\geq\lambda_2\geq\cdots>0$ denote the positive
eigenvalues of $T$, counted with multiplicity, and define the spectral
tails by $\tau_r:=\sum_{j>r}\lambda_j>0$ for integers $r\geq0$.
In particular, $\tau_0=\operatorname{tr}T$.

\begin{definition}\label[definition]{def:residual-kernel}
For $n\geq1$, let $k(x,X_n):=(k(x,x_j))_{j=1}^n$ denote the row vector
of kernel values. The Nystr\"om approximation to $k$ on $X_n$ is
\[
 k_{X_n}(x,y):=k(x,X_n)k(X_n,X_n)^{-1}k(y,X_n)^\top,
 \qquad x,y\in\Omega.
\]
For $n=0$, take $X_0=\varnothing$ and set $k_{X_0}=0$.
In either case, the residual kernel is
\begin{equation}\label{eq:residual-kernel}
 \widetilde{k}_{X_n}(x,y):=k(x,y)-k_{X_n}(x,y),
\end{equation}
and the residual kernel is the reproducing kernel of $V_{X_n}^\perp=\operatorname{ran}Q_{X_n}$, where $Q_{X_n}:=I-\Pi_{X_n}$ denotes the orthogonal projection onto $V_{X_n}^\perp$ in $\mathcal H_k$.
\end{definition}

Since $\Pi_{X_n} k(\cdot,x)=k_{X_n}(\cdot,x)$, \eqref{eq:residual-kernel} gives
$Q_{X_n} k(\cdot,x)=\widetilde{k}_{X_n}(\cdot,x)$. By the reproducing property
and the self-adjointness of $Q_{X_n}$, every $f\in\Hk$ satisfies
\[
 \begin{aligned}
 f(x)-(I_{X_n}f)(x)
 &=\langle Q_{X_n} f,k(\cdot,x)\rangle_{\Hk}\\
 &=\langle f,Q_{X_n} k(\cdot,x)\rangle_{\Hk}
 =\langle f,\widetilde{k}_{X_n}(\cdot,x)\rangle_{\Hk}.
 \end{aligned}
\]
Maximizing the absolute value over $\|f\|_{\Hk}\leq1$ gives
$P_{X_n}(x)=\|\widetilde{k}_{X_n}(\cdot,x)\|_{\Hk}$.
Thus
\begin{equation}\label{eq:power-residual}
 P_{X_n}(x)^2
 =\|Q_{X_n} k(\cdot,x)\|_{\Hk}^2
 =\langle Q_{X_n} k(\cdot,x),k(\cdot,x)\rangle_{\Hk}
 =\widetilde{k}_{X_n}(x,x).
\end{equation}

We use the residual kernel $\widetilde{k}_{X_n}$ from \cref{def:residual-kernel} to define the associated residual integral operator.

\begin{definition}\label[definition]{def:residual-operator}
Let $T_{X_n}$ be the integral operator on $L^2(\Omega)$ with kernel $k_{X_n}$, so that we have
the residual integral operator $\widetilde T_{X_n}:=T-T_{X_n}$ with kernel
$\widetilde{k}_{X_n}$. We define the residual trace associated with $X_n$ as
$\operatorname{tr}\widetilde T_{X_n}$, and the diagonal trace formula gives
\[
 \operatorname{tr}\widetilde T_{X_n}
 =\int_\Omega \widetilde{k}_{X_n}(x,x)\,\mathrm{d}x
 =\int_\Omega P_{X_n}(x)^2\,\mathrm{d}x.
\]
\end{definition}

For $g\in L^2(\Omega)$ and $x\in\Omega$, we have
\[
 \begin{aligned}
 (J\Pi_{X_n}J^*g)(x)
 &=\langle\Pi_{X_n}J^*g,k(\cdot,x)\rangle_{\Hk}
 =\langle J^*g,\Pi_{X_n} k(\cdot,x)\rangle_{\Hk}
 =\langle g,J\Pi_{X_n} k(\cdot,x)\rangle_{L^2(\Omega)}\\
 &=\int_\Omega g(y)k_{X_n}(y,x)\,\mathrm{d}y
 =\int_\Omega k_{X_n}(x,y)g(y)\,\mathrm{d}y
 =(T_{X_n}g)(x).
 \end{aligned}
\]
Thus $T_{X_n}=J\Pi_{X_n}J^*$.
Combining this identity with $T=JJ^*$ yields
\[
 \widetilde T_{X_n}=T-T_{X_n}=JJ^*-J\Pi_{X_n}J^*=JQ_{X_n}J^*.
\]
Taking $V=V_{X_n}$ in \eqref{eq:intro-error} gives
\begin{equation}\label{eq:bridge}
 \begin{aligned}
 e_2(X_n)^2
 &=\sup_{\|f\|_{\Hk}\leq1}\|JQ_{X_n}f\|_{L^2(\Omega)}^2
 =\|JQ_{X_n}\|^2=\|Q_{X_n}J^*\|^2\\
 &=\sup_{\|g\|_{L^2(\Omega)}\leq1}\|Q_{X_n}J^*g\|_{\Hk}^2\\
 &=\sup_{\|g\|_{L^2(\Omega)}\leq1}
   \langle\widetilde T_{X_n}g,g\rangle_{L^2(\Omega)}
 =\|\widetilde T_{X_n}\|.
 \end{aligned}
\end{equation}
The equalities above use the self-adjointness and idempotence of the orthogonal projection
$Q_{X_n}$, which give $(JQ_{X_n})^*=Q_{X_n}J^*$ and
\[
 JQ_{X_n}(JQ_{X_n})^*
 =JQ_{X_n}^2J^*
 =JQ_{X_n}J^*
 =\widetilde T_{X_n}.
\]

\subsection{Continuous RPCholesky}\label{sec:continuous-rpcholesky}
Using the residual kernel introduced above, we now describe the sampling method used in this work.
Starting with $X_0=\varnothing$ and $\widetilde T_{X_0}=T$, continuous RPCholesky constructs
the node sets sequentially~\cite{epperly2023kernel}.
Let $X_i=\{x_1,\ldots,x_i\}$ denote the set of the first $i$
sampled nodes, and let $\mathcal F_i=\sigma(x_1,\ldots,x_i)$
denote the $\sigma$-algebra generated by these nodes.
The next node is drawn according to
\begin{equation}\label{eq:rpc-law}
 x_{i+1}\mid\mathcal F_i\sim\rho_i(t)\,\mathrm{d}t,
 \qquad
 \rho_i(t):=\frac{\widetilde k_{X_i}(t,t)}
 {\int_\Omega\widetilde k_{X_i}(s,s)\,\mathrm{d}s},
\end{equation}
and we set $X_{i+1}=X_i\cup\{x_{i+1}\}$.

Strict positive definiteness of $k$ and the Schur complement
formula imply that $\widetilde{k}_{X_i}(x,x)>0$ for
$x\in\Omega\setminus X_i$, while
$\widetilde{k}_{X_i}(x,x)=0$ for $x\in X_i$.
Since the residual kernel is continuous and $\Omega$ is
compact with positive Lebesgue measure, the residual trace
$\operatorname{tr}\widetilde T_{X_i}$ in the denominator of
\eqref{eq:rpc-law} is finite and positive.
The conditional law of $x_{i+1}$ is absolutely
continuous with respect to Lebesgue measure, so
$x_{i+1}\notin X_i$ almost surely.
The sampling process is therefore well defined and produces distinct nodes almost surely.
In practice, this sampling rule is implemented via rejection sampling in \cref{alg:rejection} of \cref{sec:implementation}.

Write $\widetilde T_i=\widetilde T_{X_i}$. Since
$\widetilde T_i=JQ_{X_i}J^*$ and the trial spaces are nested, we have
\begin{equation}\label{eq:monotonicity}
 0\preceq\widetilde T_{i+1}\preceq\widetilde T_i\preceq T,
\end{equation}
where, for bounded self-adjoint operators $A$ and $B$ on $L^2(\Omega)$,
we write $A\preceq B$ if
$\langle(B-A)g,g\rangle_{L^2(\Omega)}\geq0$
for every $g\in L^2(\Omega)$.
Together with \eqref{eq:bridge}, this monotonicity shows that
$e_2(X_i)$ is nonincreasing in $i$.

\subsection{High-probability interpolation error bounds}
In this subsection, we present our main result, which gives a deterministic
node threshold for achieving a prescribed worst-case $L^2$ error with high probability.
The proof of \cref{thm:main} is given in \cref{sec:proof}.
The corollaries further provide a bound on the expected squared worst-case $L^2$ error
and, under two-sided polynomial eigenvalue decay, a high-probability convergence rate
that matches a deterministic lower bound up to a logarithmic factor.

\begin{theorem}\label{thm:main}
Let $(X_n)_{n\geq0}$ be the node sets generated by continuous
RPCholesky according to \eqref{eq:rpc-law}.
For an integer $r\geq1$, $u>0$, and $\delta\in(0,1)$, set
$\theta_r:=2\tau_r$ and $q_r(\delta):=\lceil\log(2r/\delta)\rceil$.
Define
\begin{equation}\label{eq:trace-budgets}
 n_r(\delta):=\min\left\{
 m\in\mathbb N:m\geq r,\quad
 \frac{m!}{(m-r)!}\,2^{-(m-r)}\leq\frac\delta2
 \right\}
\end{equation}
and
\begin{equation}\label{eq:budgets}
 N(r,u,\delta):=n_r(\delta)
 +\left\lceil\frac{\mathrm e q_r(\delta)\theta_r}{u}\right\rceil.
\end{equation}
Then
\begin{equation}\label{eq:main}
 \P\left\{e_2(X_n)^2\leq\lambda_{r+1}+u\right\}\geq1-\delta,
 \qquad\text{for all }n\geq N(r,u,\delta).
\end{equation}
In particular, let $N_r(\delta):=N(r,\lambda_{r+1},\delta)$.
With probability at least $1-\delta$,
\[
 e_2(X_n)\leq\sqrt{2\lambda_{r+1}},
 \qquad\text{for all }n\geq N_r(\delta).
\]
\end{theorem}

\Needspace{5\baselineskip}
\begin{remark}\label[remark]{rem:best-rank}
By~\citeloc{Theorem~2}{santin2016approximation},
the smallest worst-case $L^2$ projection error \eqref{eq:intro-error} over $r$-dimensional subspaces is
\[
 \inf_{\substack{V\subset\Hk\\ \dim V=r}} e_2(V)
 =\sqrt{\lambda_{r+1}}.
\]
The infimum is attained when $V$ is the span of the eigenfunctions corresponding to the $r$ largest eigenvalues of $T$.
\Cref{thm:main} shows that, with probability at least $1-\delta$,
interpolation on $X_n$ has worst-case $L^2$ error
at most $\sqrt{2}$ times the optimal error over all $r$-dimensional
subspaces of $\Hk$ for all $n\geq N_r(\delta)$.
Although the threshold depends on the spectrum, the nodes are generated without using eigenvalue information.
\end{remark}

The proof of~\citeloc{Theorem~1}{epperly2023kernel} bounds
$\|\E\widetilde T_n\|$, the norm of the expected residual operator.
The following corollary of \cref{thm:main} bounds the expected squared worst-case $L^2$ error $\E[e_2(X_n)^2]=\E\|\widetilde T_n\|$, where the equality follows from \eqref{eq:bridge}.
Under their respective sample size conditions, both results give $O(\lambda_{r+1})$
upper bounds. The present corollary controls the larger quantity, since convexity
of the operator norm gives $\|\E\widetilde T_n\|\leq\E\|\widetilde T_n\|$.

\begin{corollary}\label[corollary]{cor:expectation}
Let $(X_n)_{n\geq0}$ be the node sets generated by continuous RPCholesky
as in \cref{thm:main}. For each integer $r\geq1$, set
$\delta_r:=\min\{1/2,\lambda_{r+1}/\lambda_1\}$. Then
\begin{equation}\label{eq:expectation}
 \E[e_2(X_n)^2]\leq 2\lambda_{r+1}+\delta_r\lambda_1
 \leq 3\lambda_{r+1},
 \qquad\text{for all }n\geq N_r(\delta_r).
\end{equation}
\end{corollary}

\begin{proof}
Fix $n\geq N_r(\delta_r)$ and define the event $E_{n,r}:=\{e_2(X_n)^2\leq 2\lambda_{r+1}\}$.
Applying \eqref{eq:main} with $u=\lambda_{r+1}$ and $\delta=\delta_r$
gives $\P(E_{n,r}^c)\leq\delta_r$.
To control the error on $E_{n,r}^c$, we use the deterministic bound
\begin{equation}\label{eq:det-bound}
 e_2(X_n)^2=\|\widetilde T_n\|\leq\|T\|=\lambda_1.
\end{equation}
The inequality follows
from $0\preceq\widetilde T_n\preceq T$ in \eqref{eq:monotonicity},
and the last equality from the fact that $\lambda_1$ is the largest
eigenvalue of the positive compact operator $T$.
Splitting the expectation over $E_{n,r}$ and its complement gives
\[
 \begin{aligned}
 \E[e_2(X_n)^2]
 &=\E[e_2(X_n)^2\mathbf{1}_{E_{n,r}}]
   +\E[e_2(X_n)^2\mathbf{1}_{E_{n,r}^c}]\\
 &\leq 2\lambda_{r+1}\P(E_{n,r})+\lambda_1\P(E_{n,r}^c)\\
 &\leq 2\lambda_{r+1}+\delta_r\lambda_1.
 \end{aligned}
\]
Since $\delta_r\leq\lambda_{r+1}/\lambda_1$, the last term
$\delta_r\lambda_1$ is at most $\lambda_{r+1}$. This proves \eqref{eq:expectation}.
\end{proof}

We give an upper bound on the node threshold in \eqref{eq:budgets},
which is proved in Appendix~\ref{app:node-budget}:
\begin{equation}\label{eq:budget-order}
 N(r,u,\delta)\lesssim
 \left(r+\frac{\tau_r}{u}\right)\log\frac{2r}{\delta},
\end{equation}
where the implicit constant is absolute.
This bound is used in \cref{cor:polynomial} below, where polynomial upper and lower bounds on the eigenvalues yield corresponding error bounds on $e_2(X_n)$.

\begin{corollary}\label[corollary]{cor:polynomial}
Suppose that $\lambda_j\leq Lj^{-2s}$ for every $j\geq1$, where
$s>1/2$ and $L>0$. There is a constant $C_s$, depending only on
$s$, such that, for every integer $r\geq1$ and $\delta\in(0,1)$,
\begin{equation}\label{eq:poly-rank}
 \P\left\{e_2(X_n)\leq\sqrt{2L}\,r^{-s}\right\}\geq1-\delta,
 \qquad\text{for all }n\geq C_s r\log\frac{2r}{\delta}.
\end{equation}
Moreover, there is a constant $C_{s,L}$, depending only on $s$ and
$L$, such that, for every $\delta\in(0,1)$, with probability at
least $1-\delta$,
\begin{equation}\label{eq:poly-path}
 e_2(X_n)\leq C_{s,L}
 \left(\frac{\log(2n/\delta)}{n}\right)^s,
 \qquad\text{for all }n\geq2.
\end{equation}

If, in addition, $\lambda_j\geq L_1 j^{-2s}$ for some $L_1>0$
and every $j\geq1$, then we have the deterministic lower bound
\[
 e_2(X_n)\geq\sqrt{\lambda_{n+1}}\geq\sqrt{L_1}\,(n+1)^{-s},\qquad\text{for all }n\geq1.
\]
Hence continuous RPCholesky kernel interpolation
achieves the optimal algebraic exponent $s$, with a logarithmic loss
in the upper bound \eqref{eq:poly-path}.
\end{corollary}

\begin{proof}
Since $\lambda_j\leq L j^{-2s}$,
we have
\[
 \tau_r=\sum_{j=r+1}^{\infty}\lambda_j
 \leq L\sum_{j=r+1}^{\infty}j^{-2s}
 \leq L\int_r^{\infty}x^{-2s}\,\mathrm{d}x
 =\frac{Lr^{1-2s}}{2s-1}.
\]
In \cref{thm:main}, choose $u=Lr^{-2s}$, so that
\[
 \frac{\tau_r}{u}\leq\frac{r}{2s-1},
 \qquad\lambda_{r+1}+u\leq2Lr^{-2s}.
\]
Thus \eqref{eq:budget-order} gives
$N(r,Lr^{-2s},\delta)\leq C_s r\log(2r/\delta)$
for a constant $C_s$ depending only on $s$.
The error bound \eqref{eq:main} now yields \eqref{eq:poly-rank}.

To prove \eqref{eq:poly-path}, take $r_j=2^j$ and
$\delta_j=\delta 2^{-j-1}$ for $j\geq0$.
Choose $D_s\geq\max\{1,C_s\}$ depending only on $s$, and set
\[
 m_j=\left\lceil D_s r_j\log\frac{2r_j}{\delta_j}\right\rceil
    =\left\lceil D_s2^j\log\frac{2^{2j+2}}{\delta}\right\rceil.
\]
Define
\[
 E_j=\left\{e_2(X_{m_j})\leq\sqrt{2L}\,2^{-js}\right\},
 \qquad E_*:=\bigcap_{j=0}^{\infty} E_j.
\]
Since $m_j\geq C_s r_j\log(2r_j/\delta_j)$, applying
\eqref{eq:poly-rank} at $n=m_j$ gives $\P(E_j^c)\leq\delta_j$.
The union bound therefore yields
\[
 \P(E_*)=1-\P\!\left(\bigcup_{j=0}^{\infty}E_j^c\right)
 \geq 1-\sum_{j=0}^{\infty}\delta_j=1-\delta.
\]

We first prove \eqref{eq:poly-path} for all $n\geq m_0$ on $E_*$.
Since $m_j\uparrow\infty$, choose $j$ with
$m_j\leq n<m_{j+1}$. Since $E_*\subseteq E_j$ and $n\geq m_j$,
the monotonicity of $e_2(X_i)$ gives
\[
 e_2(X_n)\leq e_2(X_{m_j})\leq\sqrt{2L}\,2^{-js}
 \qquad\text{on }E_*.
\]
By the bounds $2^j\leq m_j\leq n$ and $n\geq2$, we have
\[
 n<m_{j+1}\leq2D_s2^j\log(16n^2/\delta)+1
 \leq C_s'2^j\log(2n/\delta),
\]
where $C_s'$ depends only on $s$.
Consequently,
\[
 e_2(X_n)\leq\sqrt{2L}\,2^{-js}
 \leq\sqrt{2L}\,(C_s')^s
 \left(\frac{\log(2n/\delta)}{n}\right)^s,
 \qquad\text{for all }n\geq m_0\text{ on }E_*.
\]

We next deal with the case $2\leq n<m_0$.
Taking square roots in \eqref{eq:det-bound} and using the eigenvalue assumption at $j=1$ yields
$e_2(X_n)\leq\sqrt{\lambda_1}\leq\sqrt L$.
Since
$m_0=\lceil D_s\log(4/\delta)\rceil\leq(D_s+1)\log(4/\delta)$
and $\log(2n/\delta)\geq\log(4/\delta)$, it follows that
\[
 \frac{\log(2n/\delta)}{n}
 \geq\frac{\log(4/\delta)}{m_0}
 \geq\frac1{D_s+1}.
\]
Hence,
\[
 e_2(X_n)\leq\sqrt L
 \leq\sqrt L\,(D_s+1)^s
 \left(\frac{\log(2n/\delta)}{n}\right)^s,\qquad\text{for all }2\leq n<m_0.
\]
Combining this with the bound for $n\geq m_0$ and
setting $C_{s,L}:=\max\{\sqrt{2L}\,(C_s')^s,\allowbreak\sqrt L\,(D_s+1)^s\}$,
which depends only on $s$ and $L$,
shows that \eqref{eq:poly-path} holds on $E_*$. Since $\P(E_*)\geq1-\delta$,
\eqref{eq:poly-path} holds with probability at least $1-\delta$.

Finally, strict positive definiteness of $k$ and the distinctness of the $n$ nodes
give $\dim V_{X_n}=n$. Applying
\cref{rem:best-rank} with $r=n$ yields $e_2(X_n)\geq\sqrt{\lambda_{n+1}}$.
The additional eigenvalue bound at $j=n+1$ yields
$\sqrt{\lambda_{n+1}}\geq\sqrt{L_1}\,(n+1)^{-s}$.
\end{proof}

The corollary applies in particular to Sobolev native spaces.
Suppose that $\Omega=\overline D$ for a bounded Lipschitz domain
$D\subset\mathbb R^d$, and that the restriction space
$\mathcal H_k|_D$ is norm-equivalent to the Sobolev space $H^\tau(D)$ for some
$\tau>d/2$. For example, a Mat\'ern kernel with smoothness parameter $\nu>0$
satisfies this norm equivalence with $\tau=\nu+d/2$~\citeloc{Proposition~3.3}{teckentrup2020convergence}.
Approximation estimates for
$H^\tau(D)\hookrightarrow L^2(D)$ give
$\lambda_j\asymp j^{-2\tau/d}$~\cite{novak2006function}.
Taking $s=\tau/d$ in \eqref{eq:poly-path} therefore bounds the
worst-case $L^2$ error by a constant multiple of
$(\log(2n/\delta)/n)^{\tau/d}$ simultaneously for all $n\geq2$
on an event of probability at least $1-\delta$.

\section{Proofs of the main results}\label{sec:proof}
In this section, we present the proof of the main result.
First, we use \cref{lem:counting} to show that the residual trace is at most
$2\tau_r$ with high probability after the first $n_r(\delta)$ nodes.
Second, we bound the probability that this trace bound holds but the residual
operator norm still exceeds $\lambda_{r+1}+u$ after further sampling.
We prove this estimate in \cref{lem:cutoff-moment} by applying the conditional
trace inequality of \cref{lem:convex-potential} to a convex
cutoff function with threshold $\lambda_{r+1}$. Together with $e_2(X_n)^2=\|\widetilde T_n\|$
from \eqref{eq:bridge}, the two estimates yield \cref{thm:main}.

\subsection{High-probability trace bound}
The following lemma provides the trace estimate needed
to control the residual operator norm.
For the corresponding matrix trace bound, see~\citeloc{Theorem~1.2}{epperly2026analysis}.

\begin{lemma}\label[lemma]{lem:counting}
For each integer $r\geq1$ and every $\varepsilon>0$, the residual
trace satisfies
\begin{equation}\label{eq:counting}
 \P\left\{\tr\widetilde T_i\geq(1+\varepsilon)\tau_r\right\}
 \leq\frac{i!}{(i-r)!}(1+\varepsilon)^{-(i-r)},
 \qquad i=r,r+1,\ldots.
\end{equation}
\end{lemma}

\begin{proof}
Fix integers $i\geq r\geq1$.
Let $\boldsymbol{\lambda}=(\lambda_j)_{j\geq1}$ be the vector of all
positive eigenvalues of $T$, arranged in nonincreasing order and counted
with multiplicity.
Write $\sigma_p(\boldsymbol{\lambda})$ for the elementary symmetric sum
of order $p$, with $\sigma_0(\boldsymbol{\lambda}):=1$ and
\[
 \sigma_p(\boldsymbol{\lambda})
 :=\sum_{1\leq j_1<\cdots<j_p}\lambda_{j_1}\cdots\lambda_{j_p},
 \qquad p\geq1.
\]
For $\boldsymbol t=(t_1,\ldots,t_i)\in\Omega^i$, write
$k(\boldsymbol t,\boldsymbol t)=(k(t_j,t_\ell))_{j,\ell=1}^i$.
We recall the determinant integral identity from~\citeloc{Proposition~2}{belhadji2020volume}:
\begin{equation}\label{eq:det-integral}
 \int_{\Omega^i}\det k(\boldsymbol t,\boldsymbol t)
 \,\mathrm d\boldsymbol t=i!\,\sigma_i(\boldsymbol{\lambda}).
\end{equation}
We give a new proof in Appendix~\ref{app:det-integral}.
In~\cite{belhadji2020volume}, the proof truncates the Mercer expansion
of $k$ as in~\eqref{eq:truncated-kernel}, takes the pointwise limit of
the resulting Cauchy--Binet expansions, and then integrates term by term.
By contrast, we reverse the last two steps by integrating the finite
Cauchy--Binet expansion before taking the limit.

For $\boldsymbol t$ with pairwise distinct entries, set $Z_0=\varnothing$ and
$Z_j=\{t_1,\ldots,t_j\}$ for $1\leq j\leq i$.
Note that the tuple $\boldsymbol t$ lists the nodes in sampling order,
and $Z_j$ is the unordered set of its first $j$ entries.
Set $\det k(Z_0,Z_0):=1$. Since $k_{Z_0}=0$ and $Z_1=\{t_1\}$,
the first residual diagonal value is
\[
 \widetilde k_{Z_0}(t_1,t_1)=k(t_1,t_1)=\det k(Z_1,Z_1).
\]
For $1\leq j<i$, order the rows and columns by sampling order.
Appending $t_{j+1}$ gives the block Gram matrix
\[
 k(Z_{j+1},Z_{j+1})=
 \begin{pmatrix}
  k(Z_j,Z_j) & k(t_{j+1},Z_j)^\top\\
  k(t_{j+1},Z_j) & k(t_{j+1},t_{j+1})
 \end{pmatrix}.
\]
The Schur complement formula gives
\[
 \begin{aligned}
 \det k(Z_{j+1},Z_{j+1})
 &=\det k(Z_j,Z_j)\bigl[k(t_{j+1},t_{j+1})\\
 &\hspace{3em}{}-k(t_{j+1},Z_j)k(Z_j,Z_j)^{-1}k(t_{j+1},Z_j)^\top\bigr].
 \end{aligned}
\]
Hence, by \eqref{eq:residual-kernel}
and the $j=0$ case above, we have
\[
 \widetilde k_{Z_j}(t_{j+1},t_{j+1})
 =\frac{\det k(Z_{j+1},Z_{j+1})}{\det k(Z_j,Z_j)},
 \qquad 0\leq j<i.
\]
Multiplying these ratios cancels the intermediate determinants, yielding
\[
 \prod_{j=0}^{i-1}\widetilde k_{Z_j}(t_{j+1},t_{j+1})
 =\frac{\det k(Z_i,Z_i)}{\det k(Z_0,Z_0)}
 =\det k(\boldsymbol t,\boldsymbol t).
\]
With respect to product Lebesgue measure, multiplying the successive
conditional densities in \eqref{eq:rpc-law} therefore gives the joint
density of $(x_1,\ldots,x_i)$ at $\boldsymbol t$:
\begin{equation}\label{eq:ordered-density}
 p_i(\boldsymbol t)
 =\prod_{j=0}^{i-1}
 \frac{\widetilde k_{Z_j}(t_{j+1},t_{j+1})}{\tr\widetilde T_{Z_j}}
 =\frac{\det k(\boldsymbol t,\boldsymbol t)}
 {\prod_{j=0}^{i-1}\tr\widetilde T_{Z_j}}
 \quad\text{almost everywhere}.
\end{equation}

Since $0\preceq T_{Z_j}\preceq T$ and $T_{Z_j}$ has rank at most $j$,
the min--max principle for eigenvalues gives
\[
 \tr\widetilde T_{Z_j}=\tr T-\tr T_{Z_j}
 \geq\sum_{i=1}^{\infty}\lambda_i-\sum_{i=1}^j\lambda_i
 =\sum_{i>j}\lambda_i=\tau_j.
\]
Fix $\varepsilon>0$ and define
$\mathcal B:=\{\boldsymbol t\in\Omega^i:
t_j\ne t_\ell$ for all $1\leq j<\ell\leq i$,
$\tr\widetilde T_{Z_i}\geq(1+\varepsilon)\tau_r\}$.
By \eqref{eq:monotonicity}, for every $\boldsymbol t\in\mathcal B$,
\[
 \tr\widetilde T_{Z_j}\geq\tr\widetilde T_{Z_i}
 \geq(1+\varepsilon)\tau_r,\qquad 0\leq j\leq i.
\]
Combining the two inequalities above, we use
$\tr\widetilde T_{Z_j}\geq\tau_j$ for $0\leq j<r$ and
$\tr\widetilde T_{Z_j}\geq(1+\varepsilon)\tau_r$ for $r\leq j<i$
on $\mathcal B$. Multiplying these bounds gives
\[
 \prod_{j=0}^{i-1}\tr\widetilde T_{Z_j}
 \geq\left(\prod_{j=0}^{r-1}\tau_j\right)
 \bigl((1+\varepsilon)\tau_r\bigr)^{i-r},
 \qquad\text{on }\mathcal B.
\]
Integrating the joint density \eqref{eq:ordered-density} and using the
denominator bound above gives
{\small
\[
 \P\bigl\{\tr\widetilde T_i\geq(1+\varepsilon)\tau_r\bigr\}
 =\int_{\mathcal B}p_i(\boldsymbol t)\,\mathrm d\boldsymbol t
 \leq\frac{\int_{\mathcal B}\det k(\boldsymbol t,\boldsymbol t)\,\mathrm d\boldsymbol t}
 {[(1+\varepsilon)\tau_r]^{i-r}\prod_{j=0}^{r-1}\tau_j}
 \leq\frac{i!\,\sigma_i(\boldsymbol{\lambda})}
 {[(1+\varepsilon)\tau_r]^{i-r}\prod_{j=0}^{r-1}\tau_j}.
\]}
The last inequality follows by enlarging the integral to $\Omega^i$
and applying \eqref{eq:det-integral}.

For $i=r$, \eqref{eq:counting} holds trivially since its right-hand side is $r!\geq1$.
Assume now that $i>r$.
To bound $\sigma_i(\boldsymbol{\lambda})$, split each increasing $i$-tuple after its first $r$ indices.
Since $j_\ell\geq\ell$ for each $\ell$, summing over the first $r$ indices gives
\[
 \sigma_r(\boldsymbol{\lambda})
 \leq\prod_{\ell=1}^r\left(\sum_{j\geq\ell}\lambda_j\right)
 =\prod_{\ell=1}^r\tau_{\ell-1}.
\]
Each of the last
$i-r$ indices $j_{r+1},\ldots,j_i$ exceeds $j_r\geq r$.
Summing over all increasing $(i-r)$-tuples of indices greater than $r$
can only increase the sum.
Therefore,
\[
 \sigma_i(\boldsymbol{\lambda})\leq
 \sigma_r(\boldsymbol{\lambda})\,
 \sigma_{i-r}(\lambda_{r+1},\lambda_{r+2},\ldots).
\]
Let $S_{i-r}$ denote the permutation group
of $\{1,\ldots,i-r\}$, and let $\pi\in S_{i-r}$ be a permutation of
these $i-r$ positions. To bound
$\sigma_{i-r}(\lambda_{r+1},\lambda_{r+2},\ldots)$, we consider
the expansion of $\tau_r^{i-r}=\left(\sum_{j>r}\lambda_j\right)^{i-r}$. In this expansion, each term is formed by choosing an index greater than $r$
independently from each of the $i-r$ sums. Every ordered tuple with distinct indices is
obtained uniquely by choosing a strictly increasing tuple
$r<j_{r+1}<\cdots<j_i$
and then applying a permutation $\pi\in S_{i-r}$ to its indices.
Therefore, all terms with distinct indices contribute
the following sum to the expansion of $\tau_r^{i-r}$:
\[
 \sum_{r<j_{r+1}<\cdots<j_i}
  \sum_{\pi\in S_{i-r}}
  \lambda_{j_{r+\pi(1)}}\cdots\lambda_{j_{r+\pi(i-r)}}=(i-r)!\,\sigma_{i-r}(\lambda_{r+1},\lambda_{r+2},\ldots).
\]
The remaining terms have repeated indices and are nonnegative.
Consequently,
\[
 \sigma_{i-r}(\lambda_{r+1},\lambda_{r+2},\ldots)
 \leq\frac{\tau_r^{\,i-r}}{(i-r)!}.
\]
Combining the bounds for the two factors yields
\[
 \sigma_i(\boldsymbol{\lambda})
 \leq \left(\prod_{j=0}^{r-1}\tau_j\right)
 \frac{\tau_r^{i-r}}{(i-r)!}.
\]
Substitution into the preceding probability estimate
proves \eqref{eq:counting}.
\end{proof}

\subsection{Conditional trace inequality}\label{sec:convex-potential}
We next derive a conditional trace inequality for convex functions
of the residual operator.
For $i\geq0$, given the set $X_i$ of the first $i$ sampled nodes, write $Q_i:=Q_{X_i}$.
In particular, $Q_0=I$ for $X_0=\varnothing$.
For the next sampled node~$x_{i+1}$, define
\[
 v_i=\frac{Q_i k(\cdot,x_{i+1})}{P_{X_i}(x_{i+1})}.
\]
Since $x_{i+1}\notin X_i$, \eqref{eq:power-residual} implies that
$v_i$ is a well-defined unit vector
in $V_{X_i}^{\perp}$.
Let $\Pi_{v_i}$ denote the orthogonal projection onto
$\operatorname{span}\{v_i\}$. Then
$\Pi_{v_i}f=\langle f,v_i\rangle_{\mathcal H_k}v_i$
for every $f\in\mathcal H_k$.
The orthogonal decomposition
$V_{X_{i+1}}=V_{X_i}\oplus\operatorname{span}\{v_i\}$ yields
$Q_{i+1}=Q_i-\Pi_{v_i}$.

Define $C_i=Q_iJ^*JQ_i=(JQ_i)^*(JQ_i)$.
Since $\widetilde T_i=(JQ_i)(JQ_i)^*$, the operators
$C_i$ and $\widetilde T_i$ have
the same nonzero eigenvalues, including multiplicities.
Consequently,
\[
 \tr C_i=\tr\widetilde T_i>0,
 \qquad
 \|C_i\|=\|\widetilde T_i\|\leq\|T\|.
\]
Using $Q_iv_i=v_i$ and the update formula for $Q_i$,
we obtain
\begin{equation}\label{eq:native-update}
 C_{i+1}=(I-\Pi_{v_i})C_i(I-\Pi_{v_i}).
\end{equation}
As a rank-one orthogonal projection, $\Pi_{v_i}$ has
trace norm $\tr\Pi_{v_i}=1$ almost surely and depends continuously on
$x_{i+1}\in\Omega\setminus X_i$ in trace norm. By Bochner
integration~\citeloc{Section~A.5.4}{steinwart2008support},
$\E[\Pi_{v_i}\mid\mathcal F_i]$ is a well-defined trace-class operator on $\mathcal H_k$.
Then we can give \hyperref[prop:conditional-projection]{the following result}.

\begin{proposition}\label[proposition]{prop:conditional-projection}
For every $i\geq0$, the following identity holds almost surely on $\mathcal H_k$:
\begin{equation}\label{eq:conditional-projection}
 \E[\Pi_{v_i}\mid\mathcal F_i]=\frac{C_i}{\tr C_i}.
\end{equation}
\end{proposition}

\begin{proof}
Condition on $\mathcal F_i$, so that $X_i$ and $Q_i$ are fixed.
By \eqref{eq:rpc-law}, the next node $x_{i+1}$ has conditional density
$\rho_i(t)=P_{X_i}(t)^2/\tr\widetilde T_i$.
For any $f\in\mathcal H_k$ and any sampled node $t\in\Omega\setminus X_i$,
substituting $v_i=Q_i k(\cdot,t)/P_{X_i}(t)$ into
$\Pi_{v_i}f=\langle f,v_i\rangle_{\mathcal H_k}v_i$ gives
\[
 \Pi_{v_i}f=
 \frac{\langle f,Q_i k(\cdot,t)\rangle_{\mathcal H_k}\,Q_i k(\cdot,t)}
      {P_{X_i}(t)^2}.
\]
Integrating against the conditional density gives
\[
 \begin{aligned}
 \E[\Pi_{v_i}f\mid\mathcal F_i]
 &=\int_{\Omega\setminus X_i}
 \frac{\langle f,Q_i k(\cdot,t)\rangle_{\mathcal H_k}\,Q_i k(\cdot,t)}
      {P_{X_i}(t)^2}\,\rho_i(t)\,\mathrm dt\\
 &=\frac{1}{\tr\widetilde T_i}
 \int_\Omega\langle f,Q_i k(\cdot,t)\rangle_{\mathcal H_k}\,
 Q_i k(\cdot,t)\,\mathrm dt\\
 &=\frac{1}{\tr\widetilde T_i}
 \int_\Omega (Q_i f)(t)\,Q_i k(\cdot,t)\,\mathrm dt\\
 &=\frac{1}{\tr\widetilde T_i}\,
 Q_i\!\int_\Omega (JQ_i f)(t)\,k(\cdot,t)\,\mathrm dt\\
 &=\frac{1}{\tr\widetilde T_i}\,Q_i J^* J Q_i f.
 \end{aligned}
\]
Here the second equality uses the fact that $Q_i k(\cdot,t)=0$ for $t\in X_i$
(since $k(\cdot,t)\in V_{X_i}$).
The second-to-last equality holds because the bounded linear operator $Q_i$
acting on $k(\cdot,t)$ can be pulled outside the integral.

Finally, $C_i=(JQ_i)^*(JQ_i)$ and $\widetilde T_i=(JQ_i)(JQ_i)^*$
have the same nonzero eigenvalues with multiplicities, so their traces
agree. The conditional integral thus acts on every $f\in\mathcal H_k$
as $C_i f/\tr C_i$, which proves \eqref{eq:conditional-projection}.
\end{proof}

Building on \cref{prop:conditional-projection},
the following lemma provides the conditional trace inequality
used in the spectral cutoff argument below.
For the corresponding matrix inequality, see~\citeloc{Lemma~4.2}{epperly2026analysis}.

\begin{lemma}\label[lemma]{lem:convex-potential}
For every $i\geq0$ and every nonnegative convex function $\psi$
on $[0,\|T\|]$ with $\psi(0)=0$, the following inequality holds
almost surely:
\begin{equation}\label{eq:convex-potential}
 \E[\tr \psi(C_{i+1})\mid\mathcal F_i]
 \leq\tr \psi(C_i)-\frac{\tr(C_i \psi(C_i))}{\tr C_i}.
\end{equation}
\end{lemma}

\begin{proof}
Let $Q$ be an orthogonal projection on $\mathcal H_k$, and let
$C$ be a nonnegative trace-class operator with $\|C\|\leq\|T\|$.
We first establish a trace bound for $\psi(QCQ)$. Set $a:=\psi(\|T\|)/\|T\|$.
The nonnegativity and convexity of $\psi$, together with $\psi(0)=0$,
imply
\[
 0\leq\psi(t)\leq at,\qquad 0\leq t\leq\|T\|.
\]
By spectral calculus,\footnote{In all applications in this paper, we can evaluate $\psi(A)$
in an orthonormal eigenbasis of $A$
by applying $\psi(A)u=\psi(\mu)u$ whenever $Au=\mu u$.}
\[
 0\preceq\psi(C)\preceq aC,\qquad
 0\preceq\psi(QCQ)\preceq aQCQ.
\]
Consequently, $\psi(C)$, $\psi(QCQ)$, and $Q\psi(C)Q$ are nonnegative
trace-class operators. In particular,
\[
 \tr\psi(QCQ)\leq a\,\tr(QCQ)\leq a\,\tr C<\infty
\]
and
\begin{equation}\label{eq:convex-trace-finite}
 \tr\bigl(Q\psi(C)Q\bigr)\leq a\,\tr(QCQ)\leq a\,\tr C<\infty.
\end{equation}

Since $C$ is self-adjoint trace class and $Q$ is an orthogonal
projection, $QCQ$ is compact, self-adjoint, and maps the closed subspace
$\operatorname{ran}Q$ into itself. Applying the spectral theorem to $QCQ$ on
$\operatorname{ran}Q$ yields eigenvectors $\{w_j\}$ of $QCQ$, with
corresponding eigenvalues $\eta_j$, that form an orthonormal basis of
$\operatorname{ran}Q$. Since each $w_j$ is a unit vector
and $Qw_j=w_j$, we have
$\eta_j=\langle w_j,Cw_j\rangle_{\mathcal H_k}$.
The spectral theorem and scalar Jensen's inequality give
\begin{equation}\label{eq:convex-jensen}
 \psi(\eta_j)=\psi\!\left(\langle w_j,Cw_j\rangle_{\mathcal H_k}\right)
 \leq\langle w_j,\psi(C)w_j\rangle_{\mathcal H_k}.
\end{equation}
Summing \eqref{eq:convex-jensen} over $j$, we obtain
\begin{equation}\label{eq:convex-compression}
 \tr\psi(QCQ)=\sum_j\psi(\eta_j)\leq\sum_j\langle w_j,\psi(C)w_j\rangle_{\mathcal H_k}=\tr\bigl(Q\psi(C)Q\bigr).
\end{equation}
To compute the traces in \eqref{eq:convex-compression},
extend $\{w_j\}$ to an orthonormal basis of $\mathcal H_k$ by adjoining
an orthonormal basis of $(\operatorname{ran}Q)^\perp$.
On $(\operatorname{ran}Q)^\perp$, $Q$ vanishes, so both
$Q\psi(C)Q$ and $QCQ$ vanish there. Since $\psi(0)=0$, $\psi(QCQ)$
also vanishes on this subspace. Thus $\tr\psi(QCQ)$ and
$\tr\bigl(Q\psi(C)Q\bigr)$ can be computed using only the
orthonormal basis $\{w_j\}$ of $\operatorname{ran}Q$.
Since all terms in \eqref{eq:convex-compression} are nonnegative, the
right-hand series converges by \eqref{eq:convex-trace-finite}, and the
left-hand series then converges by \eqref{eq:convex-jensen}.

Combining \eqref{eq:native-update} and \eqref{eq:convex-compression}
with $Q=I-\Pi_{v_i}$ and $C=C_i$, we obtain
\begin{equation}\label{eq:convex-one-step}
 \begin{aligned}
 \tr\psi(C_{i+1})
 &\leq\tr\!\left((I-\Pi_{v_i})\psi(C_i)(I-\Pi_{v_i})\right)\\
 &=\tr\psi(C_i)-\tr\bigl(\Pi_{v_i}\psi(C_i)\bigr).
 \end{aligned}
\end{equation}
The random traces
are integrable since $\tr\psi(C_j)\leq a\,\tr C_j\leq a\,\tr T$
for $j=i,i+1$. Moreover, $\tr\bigl(\Pi_{v_i}\psi(C_i)\bigr)$
is nonnegative and bounded by $\tr\psi(C_i)$. Using
\eqref{eq:conditional-projection} from \cref{prop:conditional-projection},
we obtain
\[
 \E\!\left[\tr\bigl(\Pi_{v_i}\psi(C_i)\bigr)\mid\mathcal F_i\right]
 =\tr\!\left(\E[\Pi_{v_i}\mid\mathcal F_i]\,\psi(C_i)\right)
 =\frac{\tr\bigl(C_i\psi(C_i)\bigr)}{\tr C_i}.
\]
For the first equality, $\psi(C_i)$ is fixed given
$\mathcal F_i$, and conditional expectation commutes with the trace.
Taking conditional expectations in \eqref{eq:convex-one-step} and
substituting this identity proves \eqref{eq:convex-potential}.
\end{proof}

\subsection{Spectral cutoff and interpolation error bounds}\label{sec:cutoff}
To control the residual operator norm, we apply \cref{lem:convex-potential}
to the convex function
\begin{equation}\label{eq:spectral-cutoff-function}
 \psi(t)=(t-\lambda_{r+1})_+^q,
\end{equation}
where $r,q\geq1$ are integers and $t_+:=\max\{t,0\}$.
When $\psi$ is applied to an operator, we use the operator
positive part, i.e., for a self-adjoint operator $A$, its positive part $A_+$
is defined by applying the function $t\mapsto t_+$
through spectral calculus.

The following lemma uses a bound on the residual trace to derive a
probability bound for the residual operator norm after further sampling.

\begin{lemma}\label[lemma]{lem:cutoff-moment}
Let $n_0\geq0$ be an integer, let $E\in\mathcal F_{n_0}$,
and suppose that $\tr\widetilde T_{n_0}\leq S$ on $E$
for some $S>0$.
Then, for all integers $r,q\geq1$ and every $u>0$,
\begin{equation}\label{eq:conditional-spectral}
 \P\bigl(E\cap\{\|\widetilde T_i\|>\lambda_{r+1}+u\}\bigr)
 \leq r\left(\frac{qS}{(i-n_0)u}\right)^q,\qquad \text{for every integer } i>n_0.
\end{equation}
\end{lemma}

\begin{proof}
Fix integers $r,q\geq1$. Applying $\psi$ in \eqref{eq:spectral-cutoff-function} to $C_i$ gives
$\psi(C_i)=D_i^q=(C_i-\lambda_{r+1}I)_+^q$, where $D_i:=(C_i-\lambda_{r+1}I)_+$ ($i\geq n_0$).
We first prove that, for every integer $i>n_0$,
\begin{equation}\label{eq:cutoff-moment}
 \E[\mathbf1_E\tr \psi(C_i)]\leq r\left(\frac{qS}{i-n_0}\right)^q.
\end{equation}

Since $\widetilde T_i\preceq T$, the min--max principle gives
$\lambda_{r+1}(\widetilde T_i)\leq\lambda_{r+1}(T)=\lambda_{r+1}$.
As $C_i$ and $\widetilde T_i$ have the same nonzero eigenvalues,
counted with multiplicity, at most $r$ eigenvalues of $C_i$
strictly exceed $\lambda_{r+1}$. Hence $\operatorname{rank}D_i\leq r$.
Moreover, $\|D_i\|\leq\|C_i\|=\|\widetilde T_i\|\leq\|T\|$, so
$0\leq\tr\psi(C_i)\leq r\|T\|^q$ and all the expectations below are finite.
Applying \cref{lem:convex-potential} with $\psi(t)$,
we have
\[
 \E[\tr\psi(C_{i+1})\mid\mathcal F_i]
 \leq\tr\psi(C_i)-\frac{\tr(C_i\psi(C_i))}{\tr C_i}
 \leq\tr\psi(C_i)-\frac1S\tr D_i^{q+1},\qquad\text{on }E,
\]
where the second inequality follows from $\tr C_i=\tr\widetilde T_i\leq \operatorname{tr}\widetilde T_{n_0}\leq S$
on $E$ and the fact that applying the scalar identity
$t(t-\lambda_{r+1})_+^q=(t-\lambda_{r+1})_+^{q+1}+\lambda_{r+1}(t-\lambda_{r+1})_+^q$ to the eigenvalues of $C_i$ gives
\[
 \tr(C_i\psi(C_i))=\tr D_i^{q+1}
 +\lambda_{r+1}\tr\psi(C_i)\geq\tr D_i^{q+1}.
\]
Since $D_i$ has rank at most $r$, the power-mean inequality gives
\[
 \tr D_i^{q+1}\geq r^{-1/q}(\tr\psi(C_i))^{1+1/q}.
\]
Consequently,
\begin{equation}\label{eq:conditional-decay}
 \E[\tr\psi(C_{i+1})\mid\mathcal F_i]
 \leq\tr \psi(C_i)-\frac1{Sr^{1/q}}(\tr\psi(C_i))^{1+1/q},\qquad\text{on }E.
\end{equation}

Set $s_i=\E[\mathbf1_E\tr\psi(C_i)]$.
Since $E\in\mathcal F_{n_0}\subseteq\mathcal F_i$, we multiply \eqref{eq:conditional-decay} by $\mathbf1_E$
and take expectations on both sides to obtain
\begin{equation}\label{eq:scalar-recurrence}
\begin{aligned}
 s_{i+1}
 &\leq s_i-\frac{1}{Sr^{1/q}}\,
       \E\bigl[(\mathbf1_E\tr\psi(C_i))^{1+1/q}\bigr]\\
 &\leq s_i-\frac{1}{Sr^{1/q}}\,
       \bigl(\E[\mathbf1_E\tr\psi(C_i)]\bigr)^{1+1/q}
  = s_i-\frac{s_i^{1+1/q}}{Sr^{1/q}}.
\end{aligned}
\end{equation}
The last inequality follows from Jensen's inequality for the convex function
$t\mapsto t^{1+1/q}$ on $[0,\infty)$ applied to $\mathbf1_E\tr\psi(C_i)$.

Fix an integer $i>n_0$. If $s_i=0$, the left-hand side of
\eqref{eq:cutoff-moment} is zero, so the bound holds.
Now suppose that $s_i>0$. Put $c=Sr^{1/q}$.  By \eqref{eq:scalar-recurrence}, the sequence is
nonincreasing, so
at step $i-1$, \eqref{eq:scalar-recurrence} gives
$0<s_i\leq s_{i-1}(1-s_{i-1}^{1/q}/c)$, hence $0<s_{i-1}^{1/q}/c<1$.
 Using $(1-t)^{-1/q}\geq1+t/q$ for $0\leq t<1$, we obtain
\[
 s_i^{-1/q}\geq
 s_{i-1}^{-1/q}\left(1-\frac{s_{i-1}^{1/q}}{c}\right)^{-1/q}
 \geq s_{i-1}^{-1/q}+\frac{1}{qc}.
\]
Since every term from $s_{n_0}$ through $s_i$ is positive, the same estimate
applies at each of the $i-n_0$ steps. Summing the increments gives
$s_i^{-1/q}\geq s_{n_0}^{-1/q}+(i-n_0)/(qc)\geq(i-n_0)/(qc)$.
Thus,
\[
 s_i\leq\left(\frac{qc}{i-n_0}\right)^q
 =r\left(\frac{qS}{i-n_0}\right)^q,
\]
which proves \eqref{eq:cutoff-moment}.

Finally, $C_i$ and $\widetilde T_i$ have the same
nonzero eigenvalues, so the definition of $D_i$ gives,
for every $u>0$,
\[
 \|\widetilde T_i\|>\lambda_{r+1}+u
 \quad\Longrightarrow\quad \|D_i\|>u
 \quad\Longrightarrow\quad \tr \psi(C_i)>u^q.
\]
Markov's inequality and \eqref{eq:cutoff-moment} therefore yield
\[
 \P\bigl(E\cap\{\|\widetilde T_i\|>\lambda_{r+1}+u\}\bigr)
 \leq \frac{\E[\mathbf1_E\tr \psi(C_i)]}{u^q}
 \leq r\left(\frac{qS}{(i-n_0)u}\right)^q,
\]
which proves \eqref{eq:conditional-spectral}.
\end{proof}

At the end of this section, we establish a
high-probability upper bound on the residual operator norm to prove \cref{thm:main}, taking $E$ to be the event that the residual trace
is at most $2\tau_r$ at step $n_0$. \Cref{lem:counting} bounds $\P(E^c)$,
while \cref{lem:cutoff-moment} bounds the probability that $E$ occurs and the
residual operator norm still exceeds $\lambda_{r+1}+u$ after further sampling.

\begin{proof}[Proof of \cref{thm:main}]
Fix an integer $r\geq1$, $u>0$, and $\delta\in(0,1)$.
Set $n_0=n_r(\delta)$ defined in \eqref{eq:trace-budgets} and take $E:=\{\tr\widetilde T_{n_0}\leq\theta_r\}$, where $\theta_r=2\tau_r$ as in \cref{thm:main}.
Since $\tr\widetilde T_{n_0}$ is $\mathcal F_{n_0}$-measurable,
$E\in\mathcal F_{n_0}$.
Applying \cref{lem:counting} with $\varepsilon=1$ so that
$(1+\varepsilon)\tau_r=\theta_r$, and using the choice of $n_0$, we obtain
\[
 \P(E^c)\leq\frac{n_0!}{(n_0-r)!}\,2^{-(n_0-r)}\leq\frac{\delta}{2}.
\]

To make the bound \eqref{eq:conditional-spectral} in \cref{lem:cutoff-moment} at most $\delta/2$,
take $q=q_r(\delta)=\lceil\log(2r/\delta)\rceil$ and sample
$m=\lceil\mathrm e q\theta_r/u\rceil$ additional nodes after step $n_0$.
Appendix~\ref{app:moment-sample-choice} derives these choices by solving the bound for $m$
and minimizing the resulting expression over real $q>0$ before rounding.
These choices ensure that
\[
 \frac{q\theta_r}{mu}\leq\mathrm e^{-1},
 \qquad r\mathrm e^{-q}\leq\frac\delta2.
\]
Consequently, applying \cref{lem:cutoff-moment} at $i=n_0+m$ with $S=\theta_r$ gives
\[
 \begin{aligned}
 \P\{\|\widetilde T_{n_0+m}\|>\lambda_{r+1}+u\}
 &\leq\P(E^c)
 +\P\bigl(E\cap\{\|\widetilde T_{n_0+m}\|>\lambda_{r+1}+u\}\bigr)\\
 &\leq\P(E^c)+r\left(\frac{q\theta_r}{mu}\right)^q\\
 &\leq\frac\delta2+r\mathrm e^{-q}\leq\delta.
 \end{aligned}
\]
By \eqref{eq:monotonicity},
$\|\widetilde T_n\|\leq\|\widetilde T_{n_0+m}\|$ for all
$n\geq n_0+m=N(r,u,\delta)$.
Combining this with \eqref{eq:bridge} proves \eqref{eq:main},
with the error bound holding simultaneously for all such $n$.
Taking $u=\lambda_{r+1}$ gives the final assertion.
\end{proof}

\section{Numerical experiments}\label{sec:experiments}
We first describe a rejection-sampling implementation of continuous RPCholesky.
We then assess convergence rates using exact worst-case $L^2$ errors
for a Green kernel. Finally, we compare fixed-target interpolation
accuracy and total construction time across node-selection methods
using Mat\'ern and Gaussian kernels. The code and data required to reproduce the numerical
results reported in this section are publicly available at \url{https://github.com/sufe-Ran-Zhang/Kernel_Interpolation_RPCholesky}.

\subsection{Rejection-sampling implementation}\label{sec:implementation}
The normalizing constant in \eqref{eq:rpc-law} depends on the current
node set $X_i$. To avoid integrating the residual diagonal over $\Omega$
after each node is added, we use the rejection sampler described in~\cite{epperly2023kernel}.

We assume that independent samples can be drawn from the fixed
proposal density $q_0(x)=k(x,x)/\tr T$. Given the node set $X_i$, the sampler draws
independent proposals $z\sim q_0$, accepting each with probability
$P_{X_i}(z)^2/k(z,z)$. The first accepted proposal is taken as the next
node $x_{i+1}$, whose conditional density is $\rho_i$.
\Cref{alg:rejection} implements this procedure by maintaining a Cholesky
factor of the kernel matrix.

\begin{algorithm}[!t]
\caption{Continuous RPCholesky by rejection sampling}\label{alg:rejection}
\renewcommand{\algorithmicrequire}{\textbf{Input:}}
\begin{algorithmic}[1]
\REQUIRE Kernel $k$, requested node count $n$
\STATE $X_0\gets\varnothing$; set $L_0$ to the empty matrix
\FOR{$i=0,\ldots,n-1$}
  \REPEAT
    \STATE Draw $z\sim q_0(x)\,dx$ and $U\sim\mathrm{Uniform}(0,1)$ independently
    \STATE If $i=0$, set $v$ to the empty vector; otherwise, $v\gets L_i^{-1}k(X_i,z)$
    \STATE $p\gets k(z,z)-v^\top v$
  \UNTIL{$U<p/k(z,z)$}
  \STATE $x_{i+1}\gets z$; $X_{i+1}\gets X_i\cup\{x_{i+1}\}$
  \STATE $L_{i+1}\gets\begin{pmatrix}L_i&0\\v^\top&\sqrt{p}\end{pmatrix}$
\ENDFOR
\RETURN $X_n$ and $L_n$
\end{algorithmic}
\end{algorithm}

Conditional on $\mathcal F_i$, each proposal at stage $i$ is accepted with
probability $\tr\widetilde T_i/\tr T$, which decreases as the residual trace
decays and satisfies $\tr\widetilde T_i/\tr T\geq\tau_i/\tr T$.
Excluding kernel evaluations and proposal generation,
\citeloc{Theorem~4}{epperly2023kernel}
shows that constructing $X_n$ and $L_n$ requires $O(n^3/\tau_{n-1})$
arithmetic operations in expectation.

\subsection{Numerical assessment of convergence rates}\label{sec:neumann}
We use a Green kernel~\citeloc{Section~A.2.1}{novak2008tractability} with known spectrum
to assess the convergence rate of $e_2(X_n)$ in \cref{cor:polynomial}.
On $\Omega=[0,1]$, this kernel is given by
\begin{equation}\label{eq:neumann-kernel}
 k(x,y)=
 \frac{\cosh(\min\{x,y\})\cosh(1-\max\{x,y\})}{\sinh 1}.
\end{equation}
Its native space is $H^1(\Omega)$ with the standard Sobolev inner product.
The associated integral operator $T$ has eigenfunctions
$\cos((j-1)\pi x)$ with eigenvalues
\begin{equation}\label{eq:neumann-spectrum}
 \lambda_j=\frac1{1+\pi^2(j-1)^2},\qquad j\geq1.
\end{equation}
Since $\lambda_j\asymp j^{-2}$, \cref{cor:polynomial} with $s=1$ gives
$e_2(X_n)\lesssim n^{-1}\log(2n/\delta)$ simultaneously for all $n\geq2$
with probability at least $1-\delta$. We use the optimal rank-$n$ error
$\sqrt{\lambda_{n+1}}\asymp n^{-1}$ from \cref{rem:best-rank} as a benchmark.

\begin{figure}[t]
 \centering
 \includegraphics[width=\textwidth]{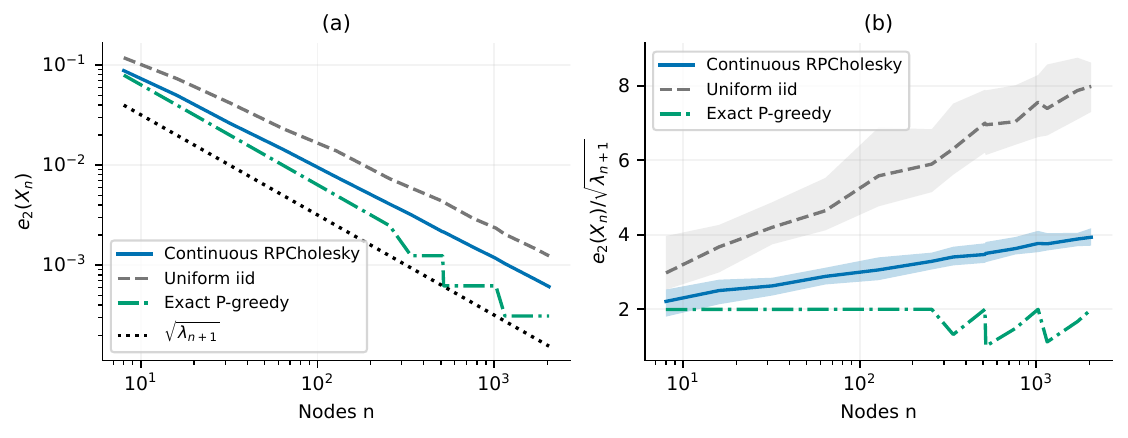}\par
 \includegraphics[width=0.508\textwidth]{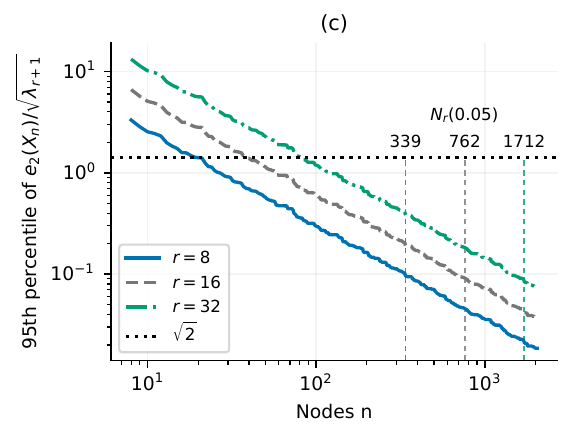}
 \caption{Worst-case $L^2$ errors for the Green kernel
 \eqref{eq:neumann-kernel}. Panel (a) shows $e_2(X_n)$ for continuous RPCholesky,
 uniform iid sampling, and exact $P$-greedy, together with the optimal rank-$n$
 benchmark $\sqrt{\lambda_{n+1}}$. Panel (b) shows the ratios
 $e_2(X_n)/\sqrt{\lambda_{n+1}}$. Each $e_2(X_n)$ is computed exactly using
 \eqref{eq:gap-formulas}. In panels (a) and (b), the curves for continuous
 RPCholesky and uniform iid sampling show medians over $100$ independent
 node sequences at each $n$. Shading in panel (b) shows the 25th--75th
 percentiles of the ratios. Panel (c) shows the empirical 95th percentile
 of $e_2(X_n)/\sqrt{\lambda_{r+1}}$ over the $100$ continuous RPCholesky
 sequences for each fixed $r\in\{8,16,32\}$. The horizontal dotted line
 marks the bound $\sqrt{2}$ from \cref{thm:main}, and the vertical dashed
 lines mark the corresponding sufficient node counts $N_r(0.05)$
 ($339$, $762$, and $1712$, respectively).}
 \label{fig:neumann}
\end{figure}

Order the nodes of a nonempty set
$X_n\subset[0,1]$ as $x_1<\cdots<x_n$. Following~\citeloc{Definition~1.4.1}{slak2020adaptive}, we use the fill distance
\[
 h_{X_n,\Omega}:=2\sup_{x\in\Omega}\min_{1\leq i\leq n}|x-x_i|.
\]
In this example, we can compute $e_2(X_n)$ exactly:
\begin{equation}\label{eq:gap-formulas}
 e_2(X_n)=\frac{h_{X_n,\Omega}}{\sqrt{h_{X_n,\Omega}^2+\pi^2}}.
\end{equation}
The proof can be found in \hyperref[app:neumann-exact]{Appendix~\ref*{app:neumann-exact}}.

We compare continuous RPCholesky with uniform
iid sampling and exact $P$-greedy. For this kernel,
as derived in \hyperref[app:neumann-greedy]{Appendix~\ref*{app:neumann-greedy}}, the exact $P$-greedy construction
starts with $x_1=0$ and $x_2=1$. At each subsequent step, we select the
midpoint of a longest interval between consecutive nodes in the current node
set. If several intervals have the same maximal length, any of their
midpoints may be selected. For each randomized method, we generate $100$
independent node sequences, each containing $2048$ nodes, and use the first $n$
nodes of each sequence at each tested node count.

The decay of the median $e_2(X_n)$ for continuous RPCholesky in
\cref{fig:neumann}(a) is consistent with the $s=1$ bound over the tested range.
As $n$ increases from $8$ to $2048$, the median ratio in \cref{fig:neumann}(b)
grows from $\NeumannRPCInitial$ to $\NeumannRPCFinal$ for continuous RPCholesky
and from $\NeumannIIDInitial$ to $\NeumannIIDFinal$ for uniform iid sampling.
At every tested node count, these ratios have a smaller median and a narrower
interquartile range for continuous RPCholesky than for uniform iid sampling.
The exact $P$-greedy ratio lies below both medians.
In \cref{fig:neumann}(c), the empirical 95th percentile of
$e_2(X_n)/\sqrt{\lambda_{r+1}}$ first falls below $\sqrt{2}$ at
$n=20,39,84$ for $r=8,16,32$, respectively. These node counts are well
below the corresponding theoretical thresholds $N_r(0.05)$ in \cref{thm:main}.

\subsection{Interpolation accuracy and construction time}\label{sec:accuracy-cost}
We compare interpolation accuracy and total construction time at prescribed
node counts in two fixed-target experiments.
Total construction time includes node selection, target evaluation
at the selected nodes, and solution of the interpolation system.
We perform $40$ independent repetitions of each method at each
node count. Within each repetition, we generate nested candidate sets
of iid uniform points in $\Omega$ using the same random seed for each
set size. For the kernels considered here, our
numerical assessment of interpolation accuracy is based on a discrete
estimate of the relative
$L^2$ error for a fixed target $f$. We obtain the
evaluation points
$\{z_i\}_{i=1}^N\subset\Omega$ from the first $N=2^{15}$ points of a Sobol
sequence~\cite{joe2008constructing} and estimate the error by
\begin{equation}\label{eq:relative-target-error}
 \widehat E_{\mathrm{rel},N}(X_n)
 =\left(\frac{\sum_{i=1}^{N}\bigl|f(z_i)-(I_{X_n}f)(z_i)\bigr|^2}
          {\sum_{i=1}^{N}|f(z_i)|^2}\right)^{1/2}.
\end{equation}

\medskip\noindent\textbf{A five-dimensional Mat\'ern kernel.}
Our first experiment uses the isotropic Mat\'ern kernel~\cite{rasmussen2006gaussian}
with smoothness parameter $\nu=5/2$ and length scale $\ell=0.4$
on $\Omega=[0,1]^5$:
\begin{equation}\label{eq:sobolev-kernel}
 k(x,y)=\left(1+\frac{\sqrt5\,\|x-y\|_2}{\ell}
 +\frac{5\|x-y\|_2^2}{3\ell^2}\right)
 \exp\!\left(-\frac{\sqrt5\,\|x-y\|_2}{\ell}\right).
\end{equation}
This kernel is continuous and strictly positive definite on $\Omega$.
Its native space can be identified with the Sobolev space $H^5(\Omega)$,
with equivalent norms~\cite{wendland2005scattered}.
As the interpolation target, we use
the smooth function from the Genz oscillatory family~\cite{kaarnioja2025explicit}
given by
\begin{equation}\label{eq:sobolev-target}
 f(x)=\cos\!\left(\frac{\pi}{2}+\pi\sum_{j=1}^{5}x_j\right),
 \qquad x\in\Omega,
\end{equation}
which belongs to $H^5(\Omega)$ and hence to $\Hk$.

\begin{figure}[t]
 \centering
 \includegraphics[width=\textwidth]{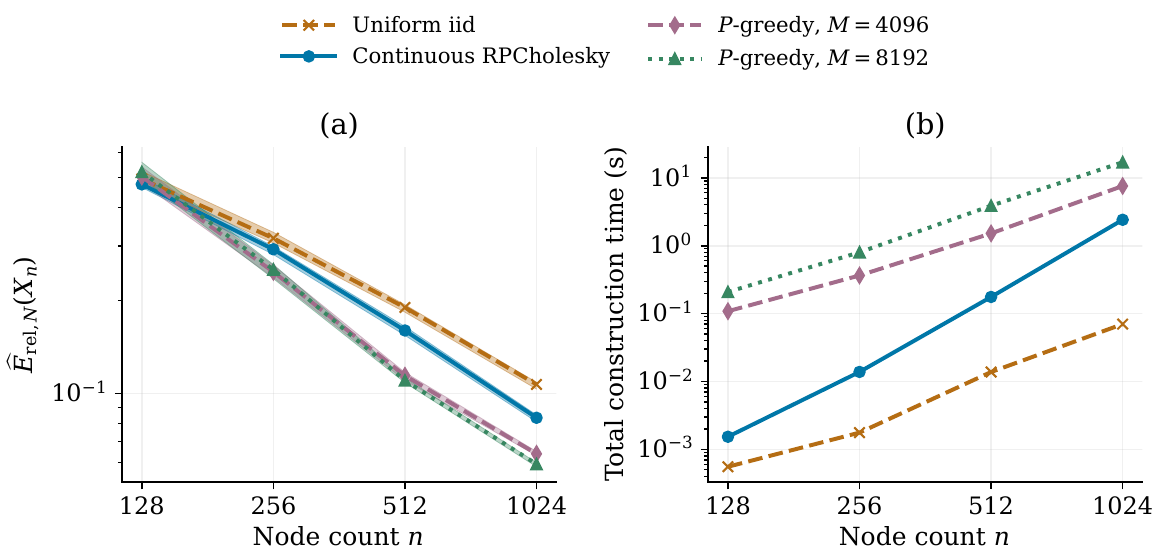}
 \caption{Interpolation of the Genz oscillatory target
 \eqref{eq:sobolev-target} with the five-dimensional Mat\'ern kernel
 \eqref{eq:sobolev-kernel}.
 Panel (a) shows estimated relative $L^2$ errors versus node count $n$;
 panel (b) shows the corresponding total construction times.
 In both panels, curves show empirical medians, computed at each $n$ from
 $40$ independent repetitions per method. Shading in panel (a) shows
 empirical 25th--75th percentile bands.}
 \label{fig:polynomial}
\end{figure}

We compare continuous RPCholesky with $P$-greedy (candidate-set
sizes $M=4096$ and $M=8192$) and uniform iid sampling. We use a common set
of evaluation points across all runs at $n\in\{128,256,512,1024\}$.
At every tested node count, continuous RPCholesky yields lower
median estimated relative $L^2(\Omega)$ interpolation errors than uniform
iid sampling (\cref{fig:polynomial}(a)) and shorter median total construction
times than both finite-candidate $P$-greedy configurations
(\cref{fig:polynomial}(b)).

\begin{table}[!ht]
\centering
\caption{Median estimated relative $L^2$ errors and total construction times
for the Genz oscillatory target \eqref{eq:sobolev-target} at $n=128,1024$,
over $40$ independent repetitions.}
\label{tab:polynomial-cost}
\small
\setlength{\tabcolsep}{4pt}
\begin{tabular*}{\linewidth}{@{\extracolsep{\fill}}lrrrr@{}}
\toprule
 & \multicolumn{2}{c}{$n=128$} & \multicolumn{2}{c}{$n=1024$} \\
\cmidrule(lr){2-3}\cmidrule(lr){4-5}
Method & Error & Time (s) & Error & Time (s) \\
\midrule
Uniform iid & 0.4937 & 0.0005547 & 0.1071 & 0.06997 \\
Continuous RPCholesky & 0.4742 & 0.001534 & 0.08356 & 2.408 \\
$P$-greedy, $M=4096$ & 0.5022 & 0.1083 & 0.0639 & 7.567 \\
$P$-greedy, $M=8192$ & 0.5201 & 0.2079 & 0.05921 & 16.94 \\
\bottomrule
\end{tabular*}
\end{table}

\begin{figure}[t]
 \centering
 \includegraphics[width=\textwidth]{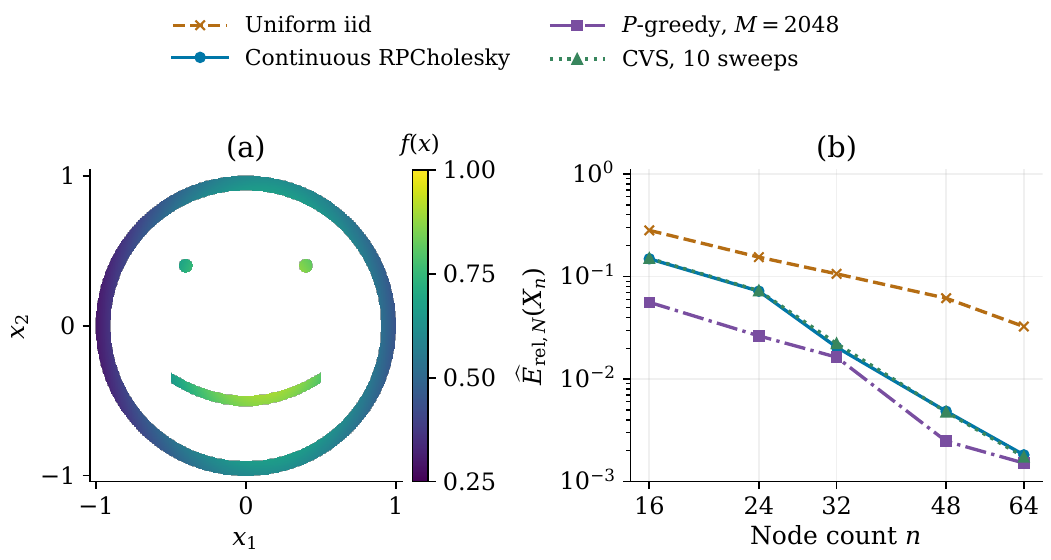}
 \caption{Interpolation of the Gaussian target \eqref{eq:smile-target}
 with the Gaussian kernel \eqref{eq:smile-gaussian-kernel} on the disconnected
 domain \eqref{eq:smile-domain}.
 Panel (a) shows the target function. Panel (b) shows
 the median estimated relative $L^2$ error for $\ell=0.31$ as a function
 of the node count $n$, based on $40$ independent repetitions per method
 at each $n$.}
 \label{fig:smile}
\end{figure}

\Cref{tab:polynomial-cost} further reports
the medians of the estimated relative $L^2(\Omega)$ errors and total
construction times at $n=128$ and $n=1024$. At $n=1024$, continuous
RPCholesky reduces the median error by $22.0\%$ relative to uniform iid
sampling and requires a
median total construction time of $2.408$~s, compared with $7.567$~s and
$16.94$~s for $P$-greedy with $M=4096$ and $8192$, respectively.
These gains reflect an accuracy--construction-time trade-off:
uniform iid sampling has the lowest median total construction time,
whereas both $P$-greedy configurations attain smaller median errors
than continuous RPCholesky at $n=256,512,1024$.

\Needspace{4\baselineskip}
\medskip\noindent\textbf{A Gaussian kernel on a disconnected domain.}
In our second experiment, we set $\ell=0.31$ in the Gaussian kernel
\begin{equation}\label{eq:smile-gaussian-kernel}
 k(x,y)=\exp\!\left(-\frac{\|x-y\|_2^2}{2\ell^2}\right).
\end{equation}
The interpolation domain $\Omega\subset\mathbb R^2$ is shaped like
a smiley face, as shown in \cref{fig:smile}(a). It is the following disjoint
union of an annulus, a curved strip, and two disks
\begin{equation}\label{eq:smile-domain}
 \begin{aligned}
 \Omega={}&\{x:0.9\leq\|x\|_2\leq1\}\,
 \cup\,\{x:|x_1|\leq0.5,\ |x_2-(0.625x_1^2-0.5)|\leq0.035\}\\
 &{}\cup B((-0.4,0.4),0.047)\cup B((0.4,0.4),0.047),
 \end{aligned}
\end{equation}
where $B(c,r)$ denotes the closed disk centered at $c$ with radius $r$.
On this domain, we interpolate the target function used by
Fornberg, Larsson, and Flyer~\citeloc{Section~6}{fornberg2011stable}:
\begin{equation}\label{eq:smile-target}
 f(x)=\exp\!\left(-(x_1-0.1)^2-\frac{x_2^2}{2}\right),
 \qquad x\in\Omega.
\end{equation}
By the Fourier characterization in~\cite{wendland2005scattered}
and the restriction property of native spaces, we have $f\in\Hk$.

In this experiment, we compare
continuous RPCholesky with CVS via Gibbs sampling~\cite{rezaei2019polynomial},
in addition to $P$-greedy and uniform iid sampling.\ The tested node counts are $n\in\{16,24,32,48,64\}$.
For $P$-greedy, we use $M=2048$ or $4096$ candidates.
The Gibbs sampler is run for $10$ or $50$ sweeps, each consisting of $n$
updates, to obtain approximate CVS samples.
Since $\Omega$ has an irregular shape, we map the Sobol points
from $[0,1]^3$ to $\Omega$ by a transformation that sends uniform
probability measure on the cube to normalized Lebesgue measure on $\Omega$.

\begin{table}[t]
\centering
\caption{Median estimated relative $L^2$ errors and total construction times
for the Gaussian target \eqref{eq:smile-target} at $n=16,64$,
over $40$ independent repetitions.}
\label{tab:smile-cost}
\small
\setlength{\tabcolsep}{4pt}
\begin{tabular*}{\linewidth}{@{\extracolsep{\fill}}lrrrr@{}}
\toprule
 & \multicolumn{2}{c}{$n=16$} & \multicolumn{2}{c}{$n=64$} \\
\cmidrule(lr){2-3}\cmidrule(lr){4-5}
Method & Error & Time (ms) & Error & Time (ms) \\
\midrule
Uniform iid & 0.2826 & 0.1089 & 0.03259 & 0.1522 \\
Continuous RPCholesky & 0.1492 & 0.3068 & 0.001825 & 7.981 \\
$P$-greedy, $M=2048$ & 0.05618 & 1.912 & 0.001518 & 9.41 \\
$P$-greedy, $M=4096$ & 0.05458 & 3.076 & 0.001584 & 17.19 \\
CVS, 10 sweeps & 0.1509 & 2.331 & 0.001742 & 407.5 \\
CVS, 50 sweeps & 0.1627 & 10.29 & 0.001785 & 1990 \\
\bottomrule
\end{tabular*}
\end{table}

\Cref{fig:smile}(b) compares the median estimated relative
$L^2(\Omega)$ errors of the tested methods. Continuous RPCholesky
achieves both lower median errors and a substantially higher convergence
order than uniform iid sampling across the tested range. Relative to CVS
with $10$ Gibbs sweeps, continuous RPCholesky attains nearly identical
median errors and a matching convergence order throughout. By contrast,
$P$-greedy with $M=2048$ achieves smaller median errors than continuous
RPCholesky at every tested node count, especially at small $n$, whereas
continuous RPCholesky exhibits a higher overall convergence order from
$n=16$ to $n=64$. Consequently, continuous RPCholesky narrows most of
the initial gap and reaches a comparable accuracy level by $n=64$.

\Cref{tab:smile-cost} further reports the median errors and
total construction times at $n=16$ and $n=64$. Uniform iid sampling has
the shortest median construction time at both node counts, but the
largest median error and lowest convergence order. Continuous RPCholesky
is faster than both $P$-greedy configurations and both CVS
configurations at these node counts. At $n=64$, its median construction
time is $7.981$~ms, compared with $9.41$~ms and $17.19$~ms for
$P$-greedy with $M=2048$ and $4096$, respectively. At comparable
accuracy and convergence order, CVS with $10$ and $50$ Gibbs sweeps
takes approximately $51$ and $249$ times as long as continuous
RPCholesky, respectively.

\section{Discussion}\label{sec:discussion}
In this work, we show that kernel interpolation at nodes
selected by continuous RPCholesky admits high-probability
error bounds in terms of the spectrum of the kernel integral
operator, together with a corresponding bound in expectation.
For the resulting target-independent node sequence, these
bounds control the worst-case $L^2$ error beyond an explicit
spectrum-dependent node threshold.
Consequently, kernel interpolation at these nodes attains the optimal
algebraic convergence rate up to a logarithmic factor when the eigenvalues
of the kernel integral operator satisfy a two-sided polynomial decay law.
Numerical experiments corroborate these bounds for the Green
kernel, showing error decay consistent with the theory well within the
theoretical node thresholds. Fixed-target tests with Mat\'ern and
Gaussian kernels further illustrate the accuracy--construction-time
trade-off relative to uniform iid sampling, $P$-greedy, and
Gibbs-sampled CVS.

Our spectral bounds provide a theoretical basis for choosing the number
of continuous RPCholesky nodes to meet a prescribed interpolation accuracy.
A natural next step is to develop computable a posteriori bounds for
the worst-case $L^2$ error.
These bounds should remain valid under adaptive stopping, allowing the
node count to be determined by a prescribed tolerance and confidence level.
Such adaptive procedures should be assessed by the total cost of attaining
the prescribed accuracy, including node selection, target evaluation,
solution of the interpolation system, and error estimation.
Another promising direction is to improve the sampling
efficiency of continuous RPCholesky for rapidly decaying spectra, where
the acceptance probability of basic rejection sampling decreases quickly.

\appendix

\section{Proof of the node threshold bound}\label{app:node-budget}
Fix an integer $r\geq1$, $u>0$, and $0<\delta<1$.
To prove \eqref{eq:budget-order}, we first derive an upper bound on
$n_r(\delta)$ by finding an integer $m\geq r$ satisfying the inequality in
\eqref{eq:trace-budgets}.
For every integer $m\geq r$, the product
$m!/(m-r)!=m(m-1)\cdots(m-r+1)$ is at most $m^r$.
Applying $\log t\leq t-1$ with $t=m/(4r)$ and multiplying by $r$ gives
$r\log\frac{m}{4r}\leq\frac m4-r$. Hence,
\[
 m^r=(4r)^r\exp\!\left(r\log\frac{m}{4r}\right)\leq(4r)^r\mathrm e^{m/4-r}.
\]
Combining this bound with
$2^{r-m}=\exp(r\log 2-m\log 2)\leq\mathrm e^{r-m/2}$ yields
\[
 \frac{m!}{(m-r)!}\,2^{-(m-r)}
 \leq m^r2^{r-m}
 \leq (4r)^r\mathrm e^{m/4-r}\,\mathrm e^{r-m/2}
 = (4r)^r\mathrm e^{-m/4}.
\]
The last expression is at most $\delta/2$ precisely when
$r\log(4r)-m/4\leq-\log(2/\delta)$, or equivalently when
$m\geq4r\log(4r)+4\log(2/\delta)$. Let $M:=\lceil4r\log(4r)+4\log(2/\delta)\rceil$.
Then $M\geq r$, so $M$ is
admissible in \eqref{eq:trace-budgets}. By minimality, $n_r(\delta)\leq M$.

We now substitute this bound into the definition of
$N(r,u,\delta)$ in \eqref{eq:budgets}. Write $\ell:=\log(2r/\delta)$.
Using $q_r(\delta)=\lceil\ell\rceil$ and $\theta_r=2\tau_r$ gives
\[
 \begin{aligned}
  N(r,u,\delta)
  &\leq 4r\log(4r)+4\log\frac{2}{\delta}+1
       +\frac{2\mathrm e\tau_r}{u}(\ell+1)+1\\
  &\leq 8r\ell+4\ell+2+\frac{2\mathrm e\tau_r}{u}(\ell+1)\\
  &\leq \left(12+\frac{2}{\log 2}\right)r\ell
       +\frac{2\mathrm e\tau_r}{u}\left(1+\frac{1}{\log 2}\right)\ell\\
  &\leq C\left(r+\frac{\tau_r}{u}\right)\log\frac{2r}{\delta},
 \end{aligned}
\]
where $C$ is independent of $r$, $u$, $\delta$, and the kernel spectrum.
This proves \eqref{eq:budget-order}.

\section{Proof of the determinant integral identity}\label{app:det-integral}
We prove \eqref{eq:det-integral} for each integer $i\geq1$.
Let $(\phi_j)_{j\geq1}$ be continuous real-valued
eigenfunctions of the kernel integral operator $T$ corresponding to $(\lambda_j)$,
orthonormal in $L^2(\Omega)$, and set
\begin{equation}\label{eq:truncated-kernel}
 k^{(M)}(x,y):=\sum_{j=1}^M\lambda_j\phi_j(x)\phi_j(y),
 \qquad M\geq i.
\end{equation}
The Cauchy--Binet formula gives
\[
 \det k^{(M)}(\boldsymbol t,\boldsymbol t)
 =\sum_{1\leq j_1<\cdots<j_i\leq M}
 \left(\prod_{p=1}^i\lambda_{j_p}\right)
 \left[\det\bigl(\phi_{j_p}(t_\ell)\bigr)_{\ell,p=1}^i\right]^2.
\]
For each increasing index tuple $(j_1,\ldots,j_i)$, expanding
the squared determinant and applying Fubini's theorem yields
\[
 \begin{aligned}
 &\int_{\Omega^i}
 \left[\det\bigl(\phi_{j_p}(t_\ell)\bigr)_{\ell,p=1}^i\right]^2
 \,\mathrm d\boldsymbol t\\
 &\quad=\sum_{\sigma,\pi\in\mathfrak S_i}
 \operatorname{sgn}(\sigma)\operatorname{sgn}(\pi)
\prod_{\ell=1}^i\int_\Omega
 \phi_{j_{\sigma(\ell)}}(t)\phi_{j_{\pi(\ell)}}(t)\,\mathrm dt\\
 &\quad=\sum_{\sigma\in\mathfrak S_i}1=i!,
 \end{aligned}
\]
where $\mathfrak S_i$ is the permutation group on $\{1,\ldots,i\}$.
Integrating the Cauchy--Binet expansion therefore gives
\[
 \int_{\Omega^i}\det k^{(M)}(\boldsymbol t,\boldsymbol t)
 \,\mathrm d\boldsymbol t
 =i!\sum_{1\leq j_1<\cdots<j_i\leq M}
 \lambda_{j_1}\cdots\lambda_{j_i}.
\]
By~\citeloc{Theorem~4.49}{steinwart2008support},
$k^{(M)}$ converges uniformly to $k$ on $\Omega\times\Omega$,
so the corresponding Gram determinants converge pointwise to
$\det k(\boldsymbol t,\boldsymbol t)$.
Their Cauchy--Binet expansions are nonnegative and nondecreasing
in $M$. As $M\to\infty$, the finite eigenvalue sum on the right
increases to $\sigma_i(\boldsymbol{\lambda})$. Monotone convergence on
the left now gives \eqref{eq:det-integral}.

\section{Choice of the moment order\texorpdfstring{\\}{ }and the number of additional nodes}\label{app:moment-sample-choice}
Fix an integer $r\geq1$, $u>0$, and $0<\delta<1$ as in \cref{thm:main}.
For a given integer $q\geq1$, requiring the bound in \eqref{eq:conditional-spectral}
with $i=n_0+m$ and $S=\theta_r$ to be at most $\delta/2$ gives
\[
 r\left(\frac{q\theta_r}{mu}\right)^q\leq\frac{\delta}{2}
 \quad\Longleftrightarrow\quad
 m\geq\frac{\theta_r}{u}\,q\left(\frac{2r}{\delta}\right)^{1/q}.
\]
Write $\ell:=\log(2r/\delta)$. To minimize the right-hand side, first allow $q$
to range over the positive reals. The factor depending on $q$ has derivative
$\frac{\mathrm d}{\mathrm dq}\bigl(q\mathrm e^{\ell/q}\bigr)=\mathrm e^{\ell/q}\left(1-\frac{\ell}{q}\right)$.
Thus, $q\mathrm e^{\ell/q}$ attains its unique minimum over $q>0$ at $q=\ell$.
Rounding up gives the integer moment order
$q=q_r(\delta)=\lceil\ell\rceil$. Since $q\geq\ell$, we have
$\mathrm e^{\ell/q}\leq\mathrm e$, so $m=\lceil\mathrm e q_r(\delta)\theta_r/u\rceil$
satisfies the required bound. Adding these $m$ nodes to the first $n_r(\delta)$
nodes gives the threshold in \eqref{eq:budgets}.

\section{Green-kernel interpolation}\label{app:neumann-error}
\subsection{Exact error formula}\label{app:neumann-exact}
Order the nodes of a nonempty set $X_n\subset[0,1]$ as $x_1<\cdots<x_n$.
From the definition of $h_{X_n,\Omega}$ in \cref{sec:neumann},
\[
 h_{X_n,\Omega}
 =\max\bigl(\{2x_1,2(1-x_n)\}\cup\{x_{i+1}-x_i:1\leq i\leq n-1\}\bigr).
\]
For $f\in\mathcal H_k$, the interpolation error $u=Q_{X_n}f$ belongs to
$H^1(\Omega)$ and vanishes on $X_n$. On each interior interval
$[x_i,x_{i+1}]$ with $1\leq i\leq n-1$, $u$ vanishes at both endpoints, so
rescaling the Poincar\'e inequality~\citeloc{Theorem~257}{hardy1952inequalities} gives
\[
 \|u\|_{L^2(x_i,x_{i+1})}
 \leq\frac{x_{i+1}-x_i}{\pi}\,\|u'\|_{L^2(x_i,x_{i+1})}.
\]
On the left boundary interval $[0,x_1]$, the bound
$\|u\|_{L^2(0,x_1)}\leq\frac{2x_1}{\pi}\,\|u'\|_{L^2(0,x_1)}$ holds
trivially when $x_1=0$. When $x_1>0$, define the even extension
$\tilde u(x)=u(|x|)$ on $[-x_1,x_1]$. Since $u\in H^1(\Omega)$ is
continuous at $0$ and $u(x_1)=0$, we have $\tilde u\in H^1(-x_1,x_1)$ with
$\tilde u(\pm x_1)=0$. Applying the rescaled Poincar\'e inequality on
$[-x_1,x_1]$ of length $2x_1$ and using
$\|\tilde u\|_{L^2(-x_1,x_1)}^2=2\|u\|_{L^2(0,x_1)}^2$ and
$\|\tilde u'\|_{L^2(-x_1,x_1)}^2=2\|u'\|_{L^2(0,x_1)}^2$ yields the same
bound on $[0,x_1]$. Similarly, on the right boundary interval $(x_n,1)$, we have
$\|u\|_{L^2(x_n,1)}\leq\frac{2(1-x_n)}{\pi}\,\|u'\|_{L^2(x_n,1)}$.
Squaring and summing over all
subintervals, we obtain
\[
 \|u\|_{L^2(\Omega)}\leq\frac{h_{X_n,\Omega}}{\pi}\,\|u'\|_{L^2(\Omega)}.
\]
Since $\|u\|_{\mathcal H_k}^2=\|u\|_{L^2(\Omega)}^2+\|u'\|_{L^2(\Omega)}^2$
and $\|u\|_{\mathcal H_k}=\|Q_{X_n}f\|_{\mathcal H_k}\leq\|f\|_{\mathcal H_k}$,
it follows that
\[
 \left(1+\frac{\pi^2}{h_{X_n,\Omega}^2}\right)\|u\|_{L^2(\Omega)}^2
 \leq\|u\|_{\mathcal H_k}^2
 \leq\|f\|_{\mathcal H_k}^2.
\]
Taking the supremum over $\|f\|_{\mathcal H_k}\leq1$ yields
$e_2(X_n)\leq h_{X_n,\Omega}/\sqrt{h_{X_n,\Omega}^2+\pi^2}$.

To attain equality, note that $h_{X_n,\Omega}>0$ since $X_n$ is finite.
Fix a subinterval $\Omega_*$ among $[0,x_1]$, $[x_n,1]$, and
$[x_i,x_{i+1}]$ for $1\leq i\leq n-1$ that realizes the maximum in
$h_{X_n,\Omega}$. Define $w$ on $\Omega_*$ by
\[
 w(x)=
 \begin{cases}
  \sin\!\left(\tfrac{\pi(x-x_i)}{h_{X_n,\Omega}}\right),
    & \text{if }\Omega_*=[x_i,x_{i+1}],\\
  \cos\!\left(\tfrac{\pi x}{h_{X_n,\Omega}}\right),
    & \text{if }\Omega_*=[0,x_1],\\
  \cos\!\left(\tfrac{\pi(1-x)}{h_{X_n,\Omega}}\right),
    & \text{if }\Omega_*=[x_n,1],
 \end{cases}
\]
and set $w=0$ on $\Omega\setminus\Omega_*$. Since $h_{X_n,\Omega}>0$,
the subinterval $\Omega_*$ has positive length, so $x_1>0$ if
$\Omega_*=[0,x_1]$ and $x_n<1$ if $\Omega_*=[x_n,1]$. In each case, $w$
vanishes at every node in $X_n$ and matches the zero extension
continuously at each endpoint of $\Omega_*$ in $X_n$, so $w$ is
continuous and piecewise smooth on $\Omega$. Hence
$w\in H^1(\Omega)=\mathcal H_k$ and $I_{X_n}w=0$, which gives
$Q_{X_n}w=w-I_{X_n}w=w$. Direct integration yields
$\|w'\|_{L^2(\Omega)}=\frac{\pi}{h_{X_n,\Omega}}\|w\|_{L^2(\Omega)}$.
Thus $f=w/\|w\|_{\mathcal H_k}$ satisfies $\|f\|_{\mathcal H_k}=1$ and
\[
 \|Q_{X_n}f\|_{L^2(\Omega)}
 =\frac{\|w\|_{L^2(\Omega)}}{\|w\|_{\mathcal H_k}}
 =\frac{h_{X_n,\Omega}}{\sqrt{h_{X_n,\Omega}^2+\pi^2}},
\]
which proves \eqref{eq:gap-formulas}.

\subsection{Exact \texorpdfstring{$P$}{P}-greedy nodes}\label{app:neumann-greedy}
Write $X_m=\{x_1,\ldots,x_m\}$ for the first $m$ $P$-greedy nodes.
For $X_0=\varnothing$, \cref{def:residual-kernel} and
\eqref{eq:neumann-kernel} give
\[
 P_{X_0}(x)^2
 =k(x,x)
 =\frac{\cosh x\cosh(1-x)}{\sinh 1}.
\]
The above expression is maximized over $[0,1]$ at $x=0$ and $x=1$,
so we choose $x_1=0$.
For $X_1=\{0\}$, \cref{def:residual-kernel} and
\eqref{eq:neumann-kernel} yield
\[
 P_{X_1}(x)^2
 =k(x,x)-\frac{k(x,0)^2}{k(0,0)}
 =\frac{\sinh x\cosh(1-x)}{\cosh 1},
\]
whose derivative is positive on $[0,1]$, so $x_2=1$.
For $m\geq2$, since $0,1\in X_m$, the nodes of $X_m$ divide $[0,1]$ into
subintervals between adjacent nodes. Fix one such subinterval $[a,b]$
and a point $x\in[a,b]$. We seek the interpolant of $y\mapsto k(y,x)$ on
$X_m$ in the form $c_a k(\cdot,a)+c_b k(\cdot,b)\in V_{X_m}$, requiring
\[
 c_a k(x_j,a)+c_b k(x_j,b)=k(x_j,x),
 \qquad 1\leq j\leq m.
\]
Every node $x_j\in X_m$ satisfies either $x_j\leq a$ or $x_j\geq b$.
If $x_j\leq a$, the minimum in \eqref{eq:neumann-kernel} is $x_j$ for all
three kernel values, so the interpolation condition becomes
\[
 \frac{\cosh x_j}{\sinh 1}
 \bigl[c_a\cosh(1-a)+c_b\cosh(1-b)\bigr]
 =\frac{\cosh x_j}{\sinh 1}\cosh(1-x).
\]
If $x_j\geq b$, the maximum in \eqref{eq:neumann-kernel} is $x_j$ for all three terms, so
\[
 \frac{\cosh(1-x_j)}{\sinh 1}
 \bigl[c_a\cosh a+c_b\cosh b\bigr]
 =\frac{\cosh(1-x_j)}{\sinh 1}\cosh x.
\]
Canceling the common positive factor in each equation eliminates $x_j$
and reduces the $m$ interpolation conditions to the $2\times2$ system
\[
 \left\{
 \begin{aligned}
  &c_a\cosh(1-a)+c_b\cosh(1-b)=\cosh(1-x),\\
  &c_a\cosh a+c_b\cosh b=\cosh x.
 \end{aligned}
 \right.
\]
Solving this system yields $c_a=\frac{\sinh(b-x)}{\sinh(b-a)}$ and
$c_b=\frac{\sinh(x-a)}{\sinh(b-a)}$. By uniqueness of kernel
interpolation,
\[
 \bigl(I_{X_m}k(\cdot,x)\bigr)(y)
 =\frac{\sinh(b-x)}{\sinh(b-a)}k(y,a)
 +\frac{\sinh(x-a)}{\sinh(b-a)}k(y,b),
 \quad y\in[0,1].
\]
Setting $y=x$ and substituting into \eqref{eq:residual-kernel} yields
\[
 P_{X_m}(x)^2
 =k(x,x)-\bigl(I_{X_m}k(\cdot,x)\bigr)(x)
 =\frac{\sinh(x-a)\sinh(b-x)}{\sinh(b-a)}.
\]
On $[a,b]$, $P_{X_m}^2$ attains its maximum $\tfrac12\tanh((b-a)/2)$ at
the midpoint $(a+b)/2$. Since this maximum increases strictly with $b-a$,
each subsequent node is the midpoint of any longest interval between
consecutive selected nodes.


\begin{thebibliography}{99}
\interlinepenalty=10000
\small
\setlength{\itemsep}{3.5pt}
\setlength{\parskip}{0pt}
\setlength{\parsep}{0pt}

\bibitem{belhadji2020volume}
A.~Belhadji, R.~Bardenet, and P.~Chainais.
Kernel interpolation with continuous volume sampling.
In \emph{Proceedings of the 37th International Conference on Machine Learning} \textbf{119}, PMLR, 2020, 725--735.

\bibitem{chen2025rpcholesky}
Y.~Chen, E.~N. Epperly, J.~A. Tropp, and R.~J. Webber.
\href{https://doi.org/10.1002/cpa.22234}{Randomly pivoted {C}holesky: {P}ractical approximation of a kernel matrix with few entry evaluations}.
\emph{Communications on Pure and Applied Mathematics} \textbf{78} (2025), no.~5, 995--1041.

\bibitem{demarchi2005near}
S.~De~Marchi, R.~Schaback, and H.~Wendland.
\href{https://doi.org/10.1007/s10444-004-1829-1}{Near-optimal data-independent point locations for radial basis function interpolation}.
\emph{Advances in Computational Mathematics} \textbf{23} (2005), no.~3, 317--330.

\bibitem{epperly2023kernel}
E.~N. Epperly and E.~Moreno.
Kernel quadrature with randomly pivoted {C}holesky.
In \emph{Advances in Neural Information Processing Systems} \textbf{36}, 2023, 65850--65868.

\bibitem{epperly2026analysis}
E.~N.~W. Epperly.
\href{https://arxiv.org/abs/2608.20633v1}{A new analysis of the randomly pivoted {Cholesky} algorithm}.
arXiv:2608.20633v1 (2026).

\bibitem{fornberg2011stable}
B.~Fornberg, E.~Larsson, and N.~Flyer.
\href{https://doi.org/10.1137/09076756X}{Stable computations with {Gaussian} radial basis functions}.
\emph{SIAM Journal on Scientific Computing} \textbf{33} (2011), no.~2, 869--892.

\bibitem{hardy1952inequalities}
G.~H. Hardy, J.~E. Littlewood, and G.~P{\'o}lya.
\emph{Inequalities}.
2nd edition, Cambridge University Press, Cambridge, 1952.

\bibitem{joe2008constructing}
S.~Joe and F.~Y. Kuo.
\href{https://doi.org/10.1137/070709359}{Constructing {Sobol'} sequences with better two-dimensional projections}.
\emph{SIAM Journal on Scientific Computing} \textbf{30} (2008), no.~5, 2635--2654.

\bibitem{kaarnioja2025explicit}
V.~Kaarnioja.
\href{https://doi.org/10.1016/j.aml.2024.109444}{Explicit solutions of {Genz} test integrals}.
\emph{Applied Mathematics Letters} \textbf{163} (2025), 109444.

\bibitem{light1998power}
W.~Light and H.~Wayne.
\href{https://doi.org/10.1006/jath.1997.3118}{On power functions and error estimates for radial basis function interpolation}.
\emph{Journal of Approximation Theory} \textbf{92} (1998), no.~2, 245--266.

\bibitem{novak2006function}
E.~Novak and H.~Triebel.
\href{https://doi.org/10.1007/s00365-005-0612-y}{Function spaces in {Lipschitz} domains and optimal rates of convergence for sampling}.
\emph{Constructive Approximation} \textbf{23} (2006), no.~3, 325--350.

\bibitem{novak2008tractability}
E.~Novak and H.~Wo{\'z}niakowski.
\emph{\href{https://doi.org/10.4171/026}{Tractability of Multivariate Problems. Volume {I}: Linear Information}}.
EMS Tracts in Mathematics, vol.~6, European Mathematical Society, Z{\"u}rich, 2008.

\bibitem{rasmussen2006gaussian}
C.~E. Rasmussen and C.~K.~I. Williams.
\emph{\href{https://gaussianprocess.org/gpml/}{Gaussian Processes for Machine Learning}}.
The MIT Press, 2006.

\bibitem{rezaei2019polynomial}
A.~Rezaei and S.~{Oveis Gharan}.
A polynomial time {MCMC} method for sampling from continuous determinantal point processes.
In \emph{Proceedings of the 36th International Conference on Machine Learning} \textbf{97}, PMLR, 2019, 5438--5447.

\bibitem{santin2017pgreedy}
G.~Santin and B.~Haasdonk.
\href{https://doi.org/10.14658/PUPJ-DRNA-2017-Special_Issue-9}{Convergence rate of the data-independent {$P$}-greedy algorithm in kernel-based approximation}.
\emph{Dolomites Research Notes on Approximation} \textbf{10} (2017), 68--78.

\bibitem{santin2016approximation}
G.~Santin and R.~Schaback.
\href{https://doi.org/10.1007/s10444-015-9449-5}{Approximation of eigenfunctions in kernel-based spaces}.
\emph{Advances in Computational Mathematics} \textbf{42} (2016), no.~4, 973--993.

\bibitem{schaback1995error}
R.~Schaback.
\href{https://doi.org/10.1007/BF02432002}{Error estimates and condition numbers for radial basis function interpolation}.
\emph{Advances in Computational Mathematics} \textbf{3} (1995), no.~3, 251--264.

\bibitem{schaback2006kernel}
R.~Schaback and H.~Wendland.
\href{https://doi.org/10.1017/S0962492906270016}{Kernel techniques: From machine learning to meshless methods}.
\emph{Acta Numerica} \textbf{15} (2006), 543--639.

\bibitem{slak2020adaptive}
J.~Slak.
\emph{\href{https://hdl.handle.net/20.500.12556/RUL-121511}{Adaptive {RBF-FD} Method}}.
PhD thesis, Faculty of Mathematics and Physics, University of Ljubljana, 2020.

\bibitem{steinwart2008support}
I.~Steinwart and A.~Christmann.
\emph{\href{https://doi.org/10.1007/978-0-387-77242-4}{Support Vector Machines}}.
Information Science and Statistics, Springer, New York, 2008.

\bibitem{teckentrup2020convergence}
A.~L. Teckentrup.
\href{https://doi.org/10.1137/19M1284816}{Convergence of {Gaussian} process regression with estimated hyper-parameters and applications in {Bayesian} inverse problems}.
\emph{SIAM/ASA Journal on Uncertainty Quantification} \textbf{8} (2020), no.~4, 1310--1337.

\bibitem{wendland2005scattered}
H.~Wendland.
\emph{\href{https://doi.org/10.1017/CBO9780511617539}{Scattered Data Approximation}}.
Cambridge University Press, 2005.

\bibitem{wenzel2024datadriven}
T.~Wenzel, F.~Marchetti, and E.~Perracchione.
\href{https://doi.org/10.1137/23M1551201}{Data-driven kernel designs for optimized greedy schemes: A machine learning perspective}.
\emph{SIAM Journal on Scientific Computing} \textbf{46} (2024), no.~1, C101--C126.

\bibitem{wenzel2021stabilized}
T.~Wenzel, G.~Santin, and B.~Haasdonk.
\href{https://doi.org/10.1016/j.jat.2020.105508}{A novel class of stabilized greedy kernel approximation algorithms: Convergence, stability and uniform point distribution}.
\emph{Journal of Approximation Theory} \textbf{262} (2021), 105508.

\end{thebibliography}
\end{document}